\documentclass[a4paper,12pt]{article}
\usepackage{hyperref}
\hypersetup{
    colorlinks=true,
    linktoc=all,
    linkcolor=red,     %choose some color if you want links to stand out
    citecolor=blue,     %choose some color if you want links to stand out
}
\usepackage{graphicx}
\usepackage{amsmath,amssymb,amsfonts,amsthm,graphics,enumitem}
\usepackage{latexsym, bm}
\usepackage{multicol}
\usepackage{indentfirst}

\usepackage{setspace}
\usepackage{tikz}
\hypersetup{pdftitle={Ore-type conditions for rainbow paths in graph collections},
    pdfauthor={Xiaoxue Zhang and Lihua You},urlcolor=blue}

\newtheorem{theorem}{Theorem}[section]
\newtheorem{lemma}{Lemma}[section]
\newtheorem{claim}{Claim}
\newtheorem{corollary}{Corollary}[section]

\newcommand{\C}{\mathcal{C}}
\newcommand{\G}{\mathbf{G}}
\setlist[enumerate]{label=(\roman*),font=\upshape,leftmargin=2.1em,itemsep=2pt,topsep=4pt,parsep=1pt}
\begin{document}
\noindent
\begin{spacing}{1}

\title {Ore-type conditions for rainbow paths\\in graph collections}
\date{}

\author{
Xiaoxue Zhang$^1$
\hspace{2.5cm}
Lihua You$^{1,2}$
}

\maketitle
\footnotetext[1]{School of Mathematical Sciences, South China Normal University, Guangzhou, 510631, P. R. China.}
\footnotetext[2]{Key Laboratory of Mathematical Foundation and Computation in Nonlinear Sciences of Guangdong Higher Education Institutes, South China Normal University.}
\footnotetext[3]{Corresponding author: Lihua You. E-mail: {\tt zhang\_xx1209@163.com} (X. Zhang), {\tt ylhua@scnu.edu.cn} (L. You).}

\begin{abstract}
Let $\G=\{G_1,\dots,G_{n-1}\}$ be a collection of not necessarily distinct graphs of order $n$ on the same vertex set $V$. A path $P$ with $V(P)\subseteq V$ is called \emph{rainbow} in $\G$ if there exists an injection $\phi\colon E(P)\to[n-1]$ such that $e\in E(G_{\phi(e)})$ for each $e\in E(P)$. We say that $\G$ is \emph{rainbow panconnected} if every two distinct vertices $x,y\in V$ can be joined by a rainbow path and, for each integer $\ell\in[d_{\G}(x,y)+1,n]$, there exists a rainbow path of $\ell$ vertices joining $x$ and $y$ in $\G$, where $d_{\G}(x,y)$ is the length of a shortest rainbow path joining $x$ and $y$ in $\G$. Let $\sigma_2(G)$ denote the minimum degree sum of two nonadjacent vertices of $G$.
In this paper, we characterize all collections $\G$ with $\sigma_2(G_i)\ge n-2$ for each $i\in[n-1]$ that contain no rainbow Hamiltonian path, answering a question of Li, Li and Li [J. Graph Theory, \textbf{104}(2)(2023), \mbox{341--359}]. Under the condition $\sigma_2(G_i)\ge n$ for each $i\in[n-1]$, we determine all pairs of distinct vertices that cannot be joined by a rainbow Hamiltonian path in $\G$. As a corollary, we obtain a rainbow version of Ore's theorem for Hamiltonian cycles. Furthermore, for $n\ge 4$, we characterize all collections $\G$ with $\sigma_2(G_i)\ge n+\lfloor n/2\rfloor-2$ for each $i\in[n-1]$ that are not rainbow panconnected. Under this condition, $\G$ is rainbow panconnected if and only if its union graph is panconnected.


\end{abstract}

\section{Introduction}

All graphs considered in this paper are simple, finite and undirected. For positive integers $a\le b$, let $[a,b]=\{a,a+1,\dots,b\}$ and $[b]=[1,b]$. Let $\G=\{G_1,\dots,G_s\}$ be a collection of not necessarily distinct graphs of order $n$ on the same vertex set $V$. For a graph $H$ with $V(H)\subseteq V$, we say that $H$ is \emph{rainbow} in $\G$ if there exists an injection $\phi\colon E(H)\to[s]$ such that $e\in E(G_{\phi(e)})$ for each $e\in E(H)$. We call $\phi(e)$ the \emph{colour} of $e$. In particular, distinct indices correspond to distinct colours even if the corresponding graphs are the same. For a survey on rainbow subgraphs in graph collections, we refer the reader to Sun, Wang and Wei \cite{SunandWang}.

For a vertex $v$ of a graph $G$, let $N_G(v)$ be the set of neighbours of $v$ in $G$, and let $d_G(v)=|N_G(v)|$. Write $\delta(G)$ for the minimum degree of $G$ and let
\[
 \sigma_2(G)=\min\{d_G(u)+d_G(v): u,v\in V(G),\ u\ne v,\ uv\notin E(G)\}.
\]
If $G$ is complete, we set $\sigma_2(G)=+\infty$. In this paper, we study Ore-type conditions for the existence of a rainbow Hamiltonian path, rainbow Hamiltonian connectivity and rainbow panconnectivity. In each of our results, the degree sum condition is imposed separately on each member of the collection.

\subsection{Rainbow Hamiltonian paths}

A \emph{Hamiltonian path} in a graph $G$ is a path that visits every vertex of $G$ exactly once. In 1952, Dirac \cite{Dirac} proved that a graph $G$ of order $n\ge 3$ contains a Hamiltonian cycle if $\delta(G)\ge n/2$. In 1960, Ore \cite{Ore60} generalized Dirac's theorem by showing that the same conclusion holds if $\sigma_2(G)\ge n$. As a consequence, a graph $G$ of order $n\ge 2$ contains a Hamiltonian path if $\sigma_2(G)\ge n-1$. Indeed, let $G'$ be obtained from $G$ by adding a new vertex adjacent to every vertex of $G$. Then $\sigma_2(G')\ge n+1$, and deleting the new vertex from a Hamiltonian cycle of $G'$ gives a Hamiltonian path in $G$.

In 2020, Joos and Kim \cite{Joos} proved a rainbow version of Dirac's theorem. They showed that a collection of $n$ graphs of order $n\ge 3$ on the same vertex set contains a rainbow Hamiltonian cycle if each graph has minimum degree at least $n/2$. In particular, if $\G=\{G_1,\dots,G_{n-1}\}$ is a collection of graphs of order $n\ge 3$ with $\delta(G_i)\ge n/2$ for each $i\in[n-1]$, then $\G$ contains a rainbow Hamiltonian path. Indeed, add $G_n=K_n$ to the collection and delete the edge of colour $n$ from a rainbow Hamiltonian cycle in the resulting collection. For odd $n$, the minimum degree bound can be reduced by one. More precisely, for a collection $\G=\{G_1,\dots,G_{n-1}\}$ of graphs of order $n$ on the same vertex set, Cheng et al.\ \cite{Cheng} proved that $\G$ contains a rainbow Hamiltonian path if $\delta(G_i)\ge (n-1)/2$ for each $i\in[n-1]$.

An edge-size condition for the existence of a rainbow Hamiltonian path was obtained by Zhang and You \cite{ZYpath}. They showed that if $n\ge 3$, $e(G_i)>\binom{n-2}{2}+2$ for each $i\in[n-1]$ and at least one $G_i$ is connected, then $\G$ contains a rainbow Hamiltonian path with two exceptions, occurring when $n=6$ and $n=8$. Here $e(G_i)=|E(G_i)|$.

If all the graphs in $\G$ coincide, then each path in $G_1$ with at most $|\G|$ edges is rainbow in $\G$. In general, even a Hamiltonian path in the union of the graphs need not be rainbow. For example, let $G_1,G_2,G_3$ be the three distinct perfect matchings of $K_4$. Their union is $K_4$, whereas the two end edges of each Hamiltonian path belong to the same member and to no other member. This example also shows that a degree sum condition on the union alone cannot guarantee a rainbow Hamiltonian path.

We denote by $K_A$ the complete graph on a vertex set $A$ and by $G[A]$ the subgraph of $G$ induced by $A$. Li, Li and Li \cite[Theorem 1.3]{Li2023} proved that a collection of $n$ graphs of order $n$ on the same vertex set with $\sigma_2(G_i)\ge n-2$ for each $i\in[n]$ contains a rainbow Hamiltonian path, with the two exceptions described in Theorem~\ref{thm:path}\ref{type:cliques} and \ref{type:independent} below for $n$ members. Since a Hamiltonian path has exactly $n-1$ edges, they asked whether the number of graphs can be reduced to $n-1$ \cite[Section~4]{Li2023}. The following theorem answers their question and gives one additional exception when $n=4$.

\begin{theorem}\label{thm:path}
Let $n\ge2$ and let $\G=\{G_1,\dots,G_{n-1}\}$ be a collection of not necessarily distinct graphs of order $n$ on the same vertex set $V$. Suppose that $\sigma_2(G_i)\ge n-2$ for each $i\in[n-1]$. Then $\G$ contains no rainbow Hamiltonian path if and only if one of the following holds.
\begin{enumerate}
\item\label{type:cliques} There is a partition $(A,B)$ of $V$ into two nonempty sets such that $G_i=K_A\cup K_B$ for each $i\in[n-1]$.
\item\label{type:independent} $n\ge4$ is even and there is a partition $(H,I)$ of $V$ with $|H|=(n-2)/2$ and $|I|=(n+2)/2$ such that, for each $i\in[n-1]$, $I$ is independent in $G_i$ and every vertex of $H$ is adjacent to every vertex of $I$ in $G_i$. The graphs $G_i[H]$ are arbitrary.
\item\label{type:matching} $n=4$ and $G_1,G_2,G_3$ are the three distinct perfect matchings of $K_4$.
\end{enumerate}
\end{theorem}

The same partition is required for all the members in \ref{type:cliques} and \ref{type:independent}. The additional exception \ref{type:matching} is the collection of three perfect matchings considered above. If we add a fourth member containing an edge $uv$, then we can use the new colour on $uv$, the colour of the perfect matching containing $uv$ on the edge disjoint from $uv$, and a third colour on an edge joining these two edges. This gives a rainbow Hamiltonian path. Each of the three exceptional collections has a pair of nonadjacent vertices of degree sum $n-2$ in each member. Thus we obtain the following corollary, which also implies the minimum degree result of Cheng et al.\ \cite{Cheng}.

\begin{corollary}\label{cor:path}
Let $n\ge2$ and let $\G=\{G_1,\dots,G_{n-1}\}$ be a collection of graphs of order $n$ on the same vertex set $V$. If $\sigma_2(G_i)\ge n-1$ for each $i\in[n-1]$, then $\G$ contains a rainbow Hamiltonian path.
\end{corollary}

The bound in Corollary~\ref{cor:path} is best possible for every $n\ge2$, as is shown by taking $n-1$ copies of $K_1\cup K_{n-1}$.

\subsection{Rainbow Hamiltonian connectivity}

We next prescribe both end vertices of a Hamiltonian path. A graph $G$ is said to be \emph{Hamiltonian connected} if every two distinct vertices of $G$ can be joined by a Hamiltonian path. We say that $\G$ is \emph{rainbow Hamiltonian connected} if there exists a rainbow Hamiltonian path joining $x$ and $y$ in $\G$ for every pair of distinct vertices $x,y\in V$.

The bound in Corollary~\ref{cor:path} does not guarantee rainbow Hamiltonian connectivity, even if it is increased by one. Indeed, let $n\ge 4$ be even and let all the $n-1$ members be identical copies of $K_{n/2,n/2}$. Then $\sigma_2(G_i)=n$ for each $i\in[n-1]$, but the end vertices of every Hamiltonian path lie in different partite sets. In 1963, Ore \cite{Ore} proved that a graph $G$ of order $n$ is Hamiltonian connected if $\sigma_2(G)\ge n+1$.

For a collection $\G=\{G_1,\dots,G_{n-1}\}$ of graphs of order $n$ on the same vertex set $V$, Sun, Wang and Wei \cite[Theorem 4]{Sun} showed that $\G$ is rainbow Hamiltonian connected if $n\ge 3$ and $\delta(G_i)\ge (n+1)/2$ for each $i\in[n-1]$. Let $G$ be the union graph of $\G$, that is, $V(G)=V$ and $E(G)=\bigcup_{i=1}^{n-1}E(G_i)$.

For a collection of $n$ graphs of order $n\ge 4$ satisfying $\sigma_2(G_i)\ge n$ for each $i\in[n]$, taking the prescribed forest in the result of Li and Luo \cite[Theorem 1.8]{LiLuo} to consist of two isolated vertices $x$ and $y$ gives two exceptional cases. With $n$ members, one colour may remain unused on a rainbow Hamiltonian path. With $n-1$ members, every colour must occur. In the following theorem, we show that the same two exceptions suffice for a collection of $n-1$ graphs.

\begin{theorem}\label{thm:connected}
Let $n\ge2$ and let $\G=\{G_1,\dots,G_{n-1}\}$ be a collection of graphs of order $n$ on the same vertex set $V$. Suppose that $\sigma_2(G_i)\ge n$ for each $i\in[n-1]$. For distinct $x,y\in V$, there is no rainbow Hamiltonian path joining $x$ and $y$ if and only if one of the following holds.
\begin{enumerate}
\item\label{hc:cut} There is a partition $(A,B)$ of $V\setminus\{x,y\}$ into two nonempty sets such that, for each $i$, $G_i-\{x,y\}=K_A\cup K_B$ and both $x$ and $y$ are adjacent to every vertex of $A\cup B$ in $G_i$. The edge $xy$ may be present or absent in each $G_i$.
\item\label{hc:ind} $n\ge4$ is even and there is a partition $(X,Y)$ of $V$ with $|X|=|Y|=n/2$ and $x,y\in X$ such that, for each $i$, $Y$ is independent in $G_i$ and all edges between $X$ and $Y$ belong to $G_i$. The graphs $G_i[X]$ are arbitrary.
\end{enumerate}
In particular, for $n\ge4$ there is a rainbow Hamiltonian path joining $x$ and $y$ if and only if deleting $x,y$ from the union graph leaves a graph with a Hamiltonian path.
\end{theorem}

Consequently, $\G$ fails to be rainbow Hamiltonian connected precisely when \ref{hc:cut} or \ref{hc:ind} holds for some pair $x,y$. In \ref{hc:ind} no two distinct vertices of $X$ can be joined by such a path. For $n=4$ the two descriptions coincide. In both cases even the union graph has no Hamiltonian path joining $x$ and $y$. Thus, under the hypotheses of Theorem~\ref{thm:connected}, $\G$ is rainbow Hamiltonian connected if and only if its union graph is Hamiltonian connected.

In \ref{hc:cut} a pair in different cliques has degree sum $n$, and in \ref{hc:ind} two vertices in $Y$ have degree sum $n$. This gives the following corollary. Its bound is sharp for each $n\ge4$, and it implies the result of Sun, Wang and Wei.

\begin{corollary}\label{cor:connected}
Let $\G=\{G_1,\dots,G_{n-1}\}$ be a collection of graphs of order $n\ge 2$ on the same vertex set $V$. If $\sigma_2(G_i)\ge n+1$ for each $i\in[n-1]$, then $\G$ is rainbow Hamiltonian connected.
\end{corollary}

An application of Theorem~\ref{thm:connected} concerns rainbow Hamiltonian cycles. Bradshaw \cite{Bradshaw} and Li, Li and Li \cite{Li2023} asked whether a collection of $n$ graphs of order $n\ge 3$ contains a rainbow Hamiltonian cycle if $\sigma_2(G_i)\ge n$ for each $i\in[n]$. Li and Luo \cite[Theorem~1.5]{LiLuo} showed that under this condition the collection is rainbow Hamiltonian connected or contains a rainbow Hamiltonian cycle. To obtain a cycle containing a given edge $xy$ in colour $j$, it suffices to find a rainbow Hamiltonian path joining $x$ and $y$ in the remaining $n-1$ graphs. Theorem~\ref{thm:connected} determines precisely when such a path exists. In Section~\ref{sec:connected}, we use this characterization to answer the above question and determine which edges can occur in a prescribed colour on a rainbow Hamiltonian cycle (Corollary~\ref{cor:cycle}).

The degree sum condition in this question differs from the one used by Li, Wang and Yan \cite{LWY} in their study of rainbow pancyclicity. They required that
\[
 d_{G_p}(u)+d_{G_q}(v)\ge n \quad\text{for all }p,q\in[n]
\]
whenever $uv$ is absent from at least one member. For example, let $n\ge 5$ and let $u,v,a,b$ be four distinct vertices of $K_n$. Obtain $G_1$ from $K_n$ by deleting all edges incident with $u$ except $ua$ and $ub$, and obtain $G_2$ similarly with $v$ in place of $u$. Let $G_3=\cdots=G_n=K_n$. Each nonadjacent pair in $G_1$ or $G_2$ has degree sum $2+(n-2)=n$. However, $uv\notin E(G_1)\cup E(G_2)$ and $d_{G_1}(u)+d_{G_2}(v)=4<n$. Thus the condition in Corollary~\ref{cor:cycle} is strictly weaker.

\subsection{Rainbow panconnectivity}

We now prescribe both the end vertices and the order of a path. A connected graph $G$ is said to be \emph{panconnected} if, for every pair of distinct vertices $x,y\in V(G)$ and each integer $\ell\in[d_G(x,y)+1,|V(G)|]$, there exists an $x$-$y$ path of $\ell$ vertices in $G$, where $d_G(x,y)$ is the length of a shortest $x$-$y$ path in $G$. Williamson \cite{Williamson} proved that a graph $G$ of order $n\ge 4$ is panconnected if $\sigma_2(G)\ge (3n-2)/2$.

We say that $\G$ is \emph{rainbow panconnected} if every two distinct vertices $x,y\in V$ can be joined by a rainbow path and, for each integer $\ell\in[d_{\G}(x,y)+1,n]$, there exists a rainbow path of $\ell$ vertices joining $x$ and $y$ in $\G$, where $d_{\G}(x,y)$ is the length of a shortest rainbow path joining $x$ and $y$ in $\G$. We call a path of $\ell$ vertices an \emph{$\ell$-path}. In particular, taking $\ell=n$ shows that every rainbow panconnected collection is rainbow Hamiltonian connected.

For a collection of $n$ graphs of order $n$ on the same vertex set, Cheng, Wang and Zhao \cite{CWZ} proved that if $\delta(G_i)\ge (n+1)/2$ for each $i\in[n]$, then there exists a rainbow cycle of each length from $3$ to $n-1$. Under the same minimum degree condition, Li, Li and Li \cite[Theorem~1.6]{Li2023} showed that the collection is rainbow panconnected apart from an exceptional family for odd $n$. For collections of $n-1$ graphs, Sun, Wang and Wei \cite{Sun} obtained the corresponding result for even $n\ge 4$ and sufficiently large odd $n$. Ma, You and Zhang \cite[Theorem~1.4]{Ma} subsequently proved it for all $n\ge 3$.

For edge-size conditions, Zhang and You \cite{ZYpan} characterized the collections $\G=\{G_1,\dots,G_{n-1}\}$ of graphs of order $n\ge 3$ that are not rainbow panconnected when $e(G_i)\ge\binom{n-1}{2}+2$ for each $i\in[n-1]$.

We consider the corresponding degree sum problem. Let $n\ge 4$ and $k=\lfloor n/2\rfloor$. If $\sigma_2(G_i)\ge n+k-1$, then $\delta(G_i)\ge k+1$. Indeed, a vertex not adjacent to all the other vertices has a nonneighbour of degree at most $n-2$. Thus rainbow panconnectivity at this bound also follows from \cite[Theorem 1.4]{Ma} once its exceptional collection is excluded. That exception requires odd $n$ and an independent set of $k$ vertices joined to a graph on $k+1$ vertices of minimum degree at least one with a component consisting of a single edge. For $n=5$ such a graph on three vertices does not exist. For odd $n\ge7$, two vertices of the independent set have degree sum $2(k+1)=n+1<n+k-1$.

If we decrease the degree sum bound by one, the minimum degree of each $G_i$ may be as small as $k$. In the following theorem, we characterize all graph collections satisfying this weaker condition that are not rainbow panconnected. For vertex-disjoint graphs $G$ and $H$, let $G\vee H$ denote their join, obtained by adding every edge between their vertex sets. Write $2K_2$ for two disjoint edges.

\begin{theorem}\label{thm:pan}
Let $n\ge4$, $k=\lfloor n/2\rfloor$ and let $\G=\{G_1,\dots,G_{n-1}\}$ be a collection of graphs of order $n$ on the same vertex set $V$. Suppose that
\[
 \sigma_2(G_i)\ge n+k-2\qquad\text{for each }i\in[n-1].
\]
Then $\G$ is not rainbow panconnected if and only if one of the following holds.
\begin{enumerate}[label=(\alph*)]
\item\label{pan:four} $n=4$ and there is a pair $a,b$ which is nonadjacent in every member. Each $G_i$ is obtained from $K_4$ by deleting $ab$ and possibly the edge disjoint from $ab$.
\item\label{pan:five} $n=5$ and there are distinct vertices $z,x,y$ such that $N_{G_i}(z)=\{x,y\}$ for every $i$. Each $G_i-z$ is a complete graph with the possible exception of the edge $xy$.
\item\label{pan:split} $n\ge6$ and there is a partition $\{x\},\{y\},A,B$ of $V$ with $|A|=k-1$ and $|B|=n-k-1$ such that, for every $i$,
\[
N_{G_i}(x)=A\cup\{y\},\qquad N_{G_i}(y)=B\cup\{x\}.
\]
If $n$ is even, $G_i[A\cup B]$ is complete. If $n$ is odd, $G_i[A\cup B]$ is obtained from the complete graph by deleting a matching contained in $A$. This matching may be empty and may depend on $i$.
\item\label{pan:seven} $n=7$ and all six members are copies of the same labelled graph $\overline K_3\vee 2K_2$.
\end{enumerate}
Moreover, if $n\ge6$, then every two distinct vertices are joined by a rainbow $\ell$-path for each $\ell\in[5,n]$, even in the exceptional collections. If $n\ge6$ and $\ell\ge n-k+2$, the set of $\ell-1$ colours may be prescribed.
\end{theorem}

Let $G$ denote the union graph of $\G$. For $n=4,5$, cases \ref{pan:four} and \ref{pan:five} are characterized by $\delta(G)=2$. All four obstructions persist in $G$. In particular, under the hypothesis of Theorem~\ref{thm:pan}, rainbow panconnectivity is equivalent to panconnectivity of the union graph. The exact degree sum bound guaranteeing rainbow panconnectivity is therefore $n+k-1=\lfloor(3n-2)/2\rfloor$. At this higher bound the colours of a path of each order from $3$ to $n$ can also be prescribed as a set. We prove this additional assertion in Corollary~\ref{cor:prescribe}.

The rest of this paper is organized as follows. In Section~\ref{sec:prelim}, we give an edge bound and introduce two rotations of a path. In Sections~\ref{sec:path}, \ref{sec:connected} and~\ref{sec:pan}, we prove Theorems~\ref{thm:path}, \ref{thm:connected} and~\ref{thm:pan}, respectively.

\section{Preliminaries}\label{sec:prelim}

For a path $P$, we denote its order by $|P|$ and its length by $|P|-1$. For $u,v\in V(P)$, we denote by $uPv$ the subpath of $P$ from $u$ to $v$, in the indicated order. We allow $u=v$, in which case $uPv$ consists of one vertex. We also regard an isolated vertex as a path with both endpoints equal to that vertex. An edge incident with an endpoint of a path is called an \emph{end edge} of the path.

Throughout the proofs of the three theorems, $\G=\{G_1,\dots,G_{n-1}\}$ is a graph collection of order $n$ on the same vertex set $V$. For simplicity, we write $E_i=E(G_i)$, $N_i(v)=N_{G_i}(v)$ and $d_i(v)=d_{G_i}(v)$. For each $e\in\binom{V}{2}$, let
\[
 \C(e)=\{i\in[n-1]:e\in E_i\}\quad\text{and}\quad r(e)=|\C(e)|.
\]
We call $r(e)$ the \emph{multiplicity} of $e$. In particular, $r(e)=0$ is allowed. If $r(e)=n-1$, we call $e$ a \emph{common edge} of $\G$. To colour a set of edges means to assign distinct colours to these edges, with each $e$ receiving a colour in $\C(e)$. We may leave some edges uncoloured. Each uncoloured edge is regarded as a pair of vertices in the complete graph $K_V$, even if its multiplicity is zero.

We first give an edge bound which will be used in the proofs of Theorems~\ref{thm:path} and~\ref{thm:connected}.

\begin{lemma}\label{lem:bound}
Let $G$ be a graph of order $n\ge2$ and let $0\le s\le 2n-2$. If $\sigma_2(G)\ge s$, then $e(G)\ge ns/4$. Equality holds if and only if $G$ is $s/2$-regular.
\end{lemma}
\begin{proof}
Let $D=\overline{G}$ and put $m=e(D)$. For each $uv\in E(D)$, we have $uv\notin E(G)$ and hence
\[
 d_D(u)+d_D(v)=2(n-1)-d_G(u)-d_G(v)\le 2(n-1)-s.
\]
Each vertex $v$ contributes $d_D(v)$ once for each of the $d_D(v)$ edges incident with it. By the Cauchy--Schwarz inequality and the degree sum formula,
\[
 \frac{4m^2}{n}=\frac{1}{n}\left(\sum_{v\in V(D)}d_D(v)\right)^2
 \le\sum_{v\in V(D)}d_D(v)^2
 =\sum_{uv\in E(D)}\bigl(d_D(u)+d_D(v)\bigr)
 \le \bigl(2(n-1)-s\bigr)m.
\]
If $m>0$, division by $m$ gives $m\le n(2(n-1)-s)/4$. This bound also holds when $m=0$ since $s\le2n-2$. Thus
\[
 e(G)=\binom n2-m\ge\binom n2-\frac{n(2(n-1)-s)}4=\frac{ns}{4}.
\]
If equality holds, then $m=n(2(n-1)-s)/4$ and equality holds in the Cauchy--Schwarz inequality. Thus every vertex of $D$ has degree $2m/n=n-1-s/2$ and every vertex of $G$ has degree $s/2$. The converse follows by summing the degrees in $G$.
\end{proof}

Let $P$ be a Hamiltonian path of $K_V$ with endpoints $a,b$, and direct $P$ from $a$ to $b$. We write $u\to v$ if $u$ immediately precedes $v$ on $P$. For each $u\to v$, we consider the two edges $av$ and $bu$. Removing $uv$ separates $P$ into $aPu$ and $vPb$. Adding $av$ gives the path $uPa\,vPb$ with endpoints $u,b$, whereas adding $bu$ gives the path $aPu\,bPv$ with endpoints $a,v$. We call either operation a \emph{rotation} of $P$. If the added edge is $uv$ itself, only its colour may change. When $u\ne a$ and $v\ne b$, adding both edges gives the Hamiltonian cycle $aPu\,bPv\,a$.

For an edge $e$, let $\chi_i(e)=1$ if $e\in E_i$ and let $\chi_i(e)=0$ otherwise. As $u\to v$ runs through the directed edges of $P$, each vertex different from $a$ occurs exactly once as $v$, and each vertex different from $b$ occurs exactly once as $u$. Consequently, for every $i\in[n-1]$,
\begin{equation}\label{eq:count}
 \sum_{u\to v\text{ on }P}\bigl(\chi_i(av)+\chi_i(bu)\bigr)=d_i(a)+d_i(b).
\end{equation}
The two terms refer to the same colour $i$. When several colours are involved, we shall apply \eqref{eq:count} to each of them separately.

\section{Proof of Theorem \ref{thm:path}}\label{sec:path}

\begin{proof}
First, we check the three exceptional collections. In \ref{type:cliques}, no edge joins $A$ and $B$, and two vertices in different parts have degree sum $|A|+|B|-2=n-2$. In \ref{type:independent}, two vertices of $I$ have degree sum $2|H|=n-2$, and two nonadjacent vertices of $H$ have degree sum at least $2|I|$. Since no two vertices of $I$ can occur consecutively on a rainbow path, such a path contains at most $|H|+1$ vertices of $I$. However, $|I|=|H|+2$. In \ref{type:matching}, every member is $1$-regular and hence has minimum degree sum $2=n-2$. The two end edges of each Hamiltonian path belong to the same perfect matching and occur in no other member. This proves that all three collections satisfy the hypothesis and contain no rainbow Hamiltonian path.

Conversely, suppose that $\G$ contains no rainbow Hamiltonian path. If $n=2$, the only member is the empty graph, which gives \ref{type:cliques}. If $n=3$, then each member has an edge since $\sigma_2(G_i)\ge1$. Two distinct edges on three vertices form a Hamiltonian path. Thus every edge of $G_1$ must coincide with every edge of $G_2$, and both graphs consist of the same edge and an isolated vertex. This also gives \ref{type:cliques}. In the remainder of this section, we assume that $n\ge4$.

We need the following lemma about two vertex-disjoint paths covering $V$. Its proof explains how a common edge allows us to change the set of unused colours while keeping two specified vertices as endpoints of different paths.

\begin{lemma}\label{lem:two}
Suppose that $\sigma_2(G_i)\ge n-2$ for each $i\in[n-1]$ and $\G$ contains no rainbow Hamiltonian path. Let $A,B$ be two vertex-disjoint paths covering $V$. Suppose that $E(A)\cup E(B)$ contains a common edge $g$ and the other $n-3$ edges have been assigned distinct colours. Then the following statements hold.
\begin{enumerate}
\item If $x$ is an endpoint of $A$ and $y$ is an endpoint of $B$, then $r(xy)=0$.
\item Every end edge of $A$ or $B$ is a common edge of $\G$.
\end{enumerate}
\end{lemma}
\begin{proof}
Leave $g$ uncoloured. There are exactly two unused colours, say $p$ and $q$. No endpoint of $A$ can be joined to an endpoint of $B$ in $G_p$ or $G_q$. Otherwise, use one of the two colours on the joining edge and the other on $g$. This gives a rainbow Hamiltonian path.

Direct $A$ from $a$ to $x$ and $B$ from $y$ to $b$. For each directed edge $u\to v$ of $A$ or $B$, we claim that
\begin{equation}\label{eq:two}
 \chi_p(av)+\chi_q(bu)\le1.
\end{equation}
Suppose to the contrary that $av\in E_p$ and $bu\in E_q$. Delete $uv$ and add $av,bu$ with colours $p,q$, respectively. Since $ab\notin E_p\cup E_q$, we have $u\ne a$ and $v\ne b$. The resulting Hamiltonian path is
\[
 \begin{cases}
 xAv\,aAu\,bBy, & uv\in E(A),\\
 xAa\,vBb\,uBy, & uv\in E(B).
 \end{cases}
\]
If $uv=g$, all the edges of this path have distinct colours. If $uv\ne g$, we assign the former colour of $uv$ to $g$, which is possible since $g$ is common. Both choices contradict our assumption. This proves \eqref{eq:two}.

The heads of the directed edges of the two paths run through $V\setminus\{a,y\}$ and the tails run through $V\setminus\{x,b\}$. Since $ay\notin E_p$ and $bx\notin E_q$, summing \eqref{eq:two} over the $n-2$ edges gives $d_p(a)+d_q(b)\le n-2$. Interchanging $p$ and $q$, we have $d_q(a)+d_p(b)\le n-2$. On the other hand, $ab\notin E_p\cup E_q$ implies
\[
 d_p(a)+d_p(b)\ge n-2\quad\text{and}\quad d_q(a)+d_q(b)\ge n-2.
\]
The sums of the left-hand sides of the two upper bounds and the two lower bounds are equal. Hence all four bounds hold with equality. As each summand in \eqref{eq:two} is at most $1$ and there are $n-2$ directed edges, we obtain
\begin{equation}\label{eq:equal}
 \chi_p(av)+\chi_q(bu)=\chi_q(av)+\chi_p(bu)=1
\end{equation}
for every $u\to v$ on either path. If $u=a$, then $bu=ba\notin E_p\cup E_q$, so $av\in E_p\cap E_q$. If $v=b$, then $av=ab\notin E_p\cup E_q$, so $bu\in E_p\cap E_q$. Reversing the directions of the paths as needed, we see that all their end edges belong to both $E_p$ and $E_q$.

It remains to prove both statements for a colour $c$ already used on an edge $uv$. Fix the endpoints $x$ and $y$ in (i) and keep the directions from $a$ to $x$ and from $y$ to $b$. By \eqref{eq:equal}, exactly one of $av\in E_p$ and $bu\in E_q$ holds. Delete $uv$ and add the available edge with the corresponding colour. This operation leaves $g$ in place and makes $c$ unused. The following table lists the two resulting paths in each case.
\[
\begin{array}{c|c|c|c}
 \text{Deleted edge} &\text{Added edge}&\text{Path ending at }x&\text{Path ending at }y\\ \hline
 uv\in E(A)&av&uAa\,vAx&bBy\\
 uv\in E(A)&bu&vAx&aAu\,bBy\\
 uv\in E(B)&av&bBv\,aAx&uBy\\
 uv\in E(B)&bu&aAx&vBb\,uBy
\end{array}
\]
Here a segment may consist of a single vertex. If the added edge coincides with $uv$, the operation just changes its colour. In all cases $x$ and $y$ are still endpoints of different paths. Applying the assertion already proved for unused colours to these two paths gives $xy\notin E_c$. If the original end edge at $x$ exists and has been retained, it is still an end edge and hence belongs to $E_c$. If it has been deleted, then it was $uv$ and already belonged to $E_c$. The same argument applies to the end edge at $y$. This proves both statements for every colour.
\end{proof}

Starting with $\G$, add an edge to one member at a time as long as the collection still contains no rainbow Hamiltonian path. Adding edges preserves the degree sum condition, since each pair which remains nonadjacent was already nonadjacent and neither degree decreases. The process terminates after finitely many steps. For simplicity, we denote the resulting maximal collection by $\G$. At the end of the proof we show that the original collection has the same form.

If $e\in\binom V2$ satisfies $r(e)<n-1$, choose $p\in[n-1]\setminus\C(e)$. Adding $e$ to $G_p$ produces a rainbow Hamiltonian path. This path must use $e$ with colour $p$, since otherwise it would already be rainbow in $\G$. Erasing the colour $p$ gives a Hamiltonian path of $K_V$ on which $e$ is the only uncoloured edge and the other $n-2$ edges use exactly the colours in $[n-1]\setminus\{p\}$. This observation holds for each missing colour of $e$, including the case $r(e)=0$.

\medskip
\noindent\textbf{Case 1.} The maximal collection $\G$ has a common edge.

Let $U$ be the graph on $V$ with edge set $\bigcup_{i=1}^{n-1}E_i$. If $U$ is disconnected, let $A$ be the vertex set of one component and let $B=V\setminus A$. For every $x\in A$, $y\in B$ and $i\in[n-1]$, we have
\[
 n-2\le d_i(x)+d_i(y)\le (|A|-1)+(|B|-1)=n-2.
\]
Hence $d_i(x)=|A|-1$ and $d_i(y)=|B|-1$. As $x$ and $y$ were arbitrary, $G_i=K_A\cup K_B$ for each $i\in[n-1]$, which gives \ref{type:cliques}.

Suppose that $U$ is connected. We first show that every edge of $U$ is common. Otherwise, by the connectedness of $U$, there is a sequence of edges starting with a common edge and ending with a noncommon edge such that consecutive edges have a common endpoint. Taking the first noncommon edge of this sequence and its predecessor, we obtain two edges $g=xz$ and $e=xy$ with
\[
 r(g)=n-1\quad\text{and}\quad 1\le r(e)\le n-2.
\]
By maximality, there is a Hamiltonian path of $K_V$ on which $e$ alone is uncoloured. Deleting $e$ gives two paths covering $V$ whose $n-2$ edges have pairwise distinct colours. Denote their union by $F$. The vertices $x$ and $y$ are endpoints of different paths. If $F$ contained a common edge, we could erase its colour and apply Lemma~\ref{lem:two}(i) to obtain $r(xy)=0$, contrary to the choice of $e$. Thus $F$ contains no common edge. In particular, $g\notin E(F)$.

We now insert $g=xz$ into $F$. If $z$ is on the path containing $x$, delete the edge incident with $z$ on the subpath from $z$ to $x$. This breaks the cycle just formed and leaves a path on the same vertex set. Suppose instead that $z$ is on the other path. If $z$ is an endpoint, we can assign the unique unused colour to $g$ and obtain a rainbow Hamiltonian path. Thus $z$ is an internal vertex. After inserting $g$, delete one of the two original edges at $z$. This separates the resulting tree into two paths, since the degree of $z$ drops from three to two and all other degrees are at most two.

In both cases we have two paths covering $V$ which contain $g$ and retain the colours of all the other edges. By Lemma~\ref{lem:two}(ii), all their end edges are common. These two paths have $n-2\ge2$ edges in total, so they have at least two distinct end edges. At least one of them belongs to $F$, contrary to the fact that $F$ contains no common edge. It follows that $G_1=\dots=G_{n-1}=U$.

Write $G=U$. Since the $n-1$ members coincide, the edges of a Hamiltonian path in $G$ could be assigned all $n-1$ colours in an arbitrary order. Thus $G$ contains no Hamiltonian path. Let $P=v_1v_2\cdots v_s$ be a longest path in $G$ with endpoints $a=v_1$ and $b=v_s$. Since $G$ is connected, $3\le s\le n-1$. By the choice of $P$, all neighbours of $a$ and $b$ lie on $P$.

There is no cycle with vertex set $V(P)$. In fact, if such a cycle existed, the connectedness of $G$ and $s<n$ would give an edge from a vertex outside the cycle to a vertex on it. Starting with this edge and then following the cycle until all its vertices have been visited would produce an $(s+1)$-path. In particular, $ab\notin E(G)$. Moreover, for each $j\in[s-1]$, at most one of $av_{j+1}$ and $bv_j$ belongs to $E(G)$, since otherwise $v_1Pv_j\,v_sPv_{j+1}\,v_1$ would be a cycle on $V(P)$. Counting the neighbours of $a$ and $b$ gives
\[
 n-2\le d_G(a)+d_G(b)\le s-1\le n-2.
\]
Thus $s=n-1$ and $d_G(a)+d_G(b)=n-2$.

Let $z$ be the only vertex outside $P$. It is adjacent to neither endpoint and cannot be adjacent to two consecutive vertices of $P$, since either possibility would extend $P$. Among the $n-3$ internal vertices of $P$, at most $\lceil(n-3)/2\rceil$ are therefore adjacent to $z$. Applying the degree sum condition to $az$ and $bz$ gives
\[
 n-2=2(n-2)-d_G(a)-d_G(b)\le2d_G(z)
 \le 2\left\lfloor\frac{n-2}{2}\right\rfloor.
\]
It follows that $n=2m$ and $d_G(z)=m-1$. Among the $2m-3$ successive vertices $v_2,\dots,v_{2m-2}$, there must be at least one nonneighbour between each two successive neighbours of $z$. The $m-1$ neighbours and the $m-2$ required nonneighbours account for all $2m-3$ positions. Hence
\[
N_G(z)=H=\{v_2,v_4,\dots,v_{2m-2}\}.
\]
For each odd $j\in[2m-1]$, replace $v_j$ by $z$ in the vertex sequence of $P$. Its one or two neighbours along $P$ are in $H$, so this gives another longest path. Its even positions still contain precisely the vertices of $H$, and its only outside vertex is $v_j$. Applying the preceding argument to this longest path gives $N_G(v_j)=H$. Consequently, every vertex of $I=V\setminus H$ has neighbourhood $H$. Since $|H|=m-1$ and $|I|=m+1$, we obtain \ref{type:independent}.

\medskip
\noindent\textbf{Case 2.} The maximal collection $\G$ has no common edge.

In this case $r(e)<n-1$ for \emph{every} $e\in\binom V2$. Hence the maximality argument applies to every pair of distinct vertices. We shall first determine all the multiplicities and then use the equality conditions in the resulting count.

\begin{claim}\label{cl:mult}
We have $n=2m$ for some integer $m$, $r(e)=m-1$ for every $e\in\binom V2$, and each $G_i$ is $(m-1)$-regular.
\end{claim}
\begin{proof}
Fix $e\in\binom V2$ and take a Hamiltonian path $P$ of $K_V$ on which only $e$ is uncoloured and the remaining edges have distinct colours. Let $p$ be the unique unused colour and write $S=\C(e)$. Direct $P$ from $a$ to $b$. We have $p\notin S$, since otherwise we could colour $e$ with $p$. Also, $ab\notin E_p$, since otherwise adding $ab$ with colour $p$ and deleting $e$ would give a rainbow Hamiltonian path.

Consider a directed edge $u\to v$ on $P$ such that $uv=e$ or the colour of $uv$ belongs to $S$. We show that
\begin{equation}\label{eq:zero}
 av\notin E_p\quad\text{and}\quad bu\notin E_p.
\end{equation}
If $av\in E_p$, delete $uv$ and add $av$ with colour $p$ to obtain $uPa\,vPb$. If $uv=e$, this path is already rainbow. If $uv\ne e$, the former colour of $uv$ belongs to $S$ and can be assigned to $e$. This also gives a rainbow Hamiltonian path. If $bu\in E_p$, use $aPu\,bPv$ in the same way, assigning $p$ to $bu$ and the former colour of $uv$ to $e$ whenever $uv\ne e$. This proves \eqref{eq:zero}.

Since $p\notin S$, each of the $r(e)$ colours of $S$ occurs on exactly one of the coloured edges of $P$. By \eqref{eq:zero}, the uncoloured edge $e$ and these $r(e)$ distinct edges all contribute zero to \eqref{eq:count}. Each remaining edge contributes at most two. Since $ab\notin E_p$, we obtain
\begin{equation}\label{eq:mult}
 n-2\le d_p(a)+d_p(b)\le 2\bigl(n-1-(1+r(e))\bigr)=2(n-2-r(e)).
\end{equation}
This gives $r(e)\le(n-2)/2$ for every pair $e$.

By Lemma~\ref{lem:bound}, $e(G_i)\ge n(n-2)/4$ for each $i\in[n-1]$. Counting the pairs $(e,i)$ with $e\in E_i$ in two ways gives
\[
 \binom n2\frac{n-2}{2}
 \ \ge\sum_{e\in\binom V2}r(e)
 =\sum_{i=1}^{n-1}e(G_i)
 \ \ge(n-1)\frac{n(n-2)}4.
\]
The first and last expressions are equal. Hence each multiplicity equals $(n-2)/2$ and each $G_i$ attains equality in Lemma~\ref{lem:bound}. In particular, $n$ is even, say $n=2m$, and each member is $(m-1)$-regular.
\end{proof}

Keep $e$ fixed. For each path $P$ as in the proof of Claim~\ref{cl:mult}, let $a,b$ be its endpoints, $p$ its unused colour and
\[
T=[n-1]\setminus\bigl(\C(e)\cup\{p\}\bigr).
\]
Here $\C(e)$ depends only on $e$, whereas $T$ may change when the unused colour changes. We have $|T|=m-1$. By Claim~\ref{cl:mult}, equality holds throughout \eqref{eq:mult}. Thus each of the $m-1$ edges whose assigned colours belong to $T$ must contribute two to \eqref{eq:count}. In other words, for every such edge $u\to v$,
\begin{equation}\label{eq:both}
 av\in E_p\quad\text{and}\quad bu\in E_p.
\end{equation}
Since $ab\notin E_p$, none of these edges is an end edge. The preceding argument used only the fact that $e$ was the sole uncoloured edge of the Hamiltonian path and that all the other edges received distinct colours. Thus \eqref{eq:both} also applies after a rotation that preserves these properties.

\begin{claim}\label{cl:support}
For every such path $P$, we have $\C(ab)=T$. Moreover, $\C(uv)=T$ for each edge $uv$ of $P$ whose assigned colour belongs to $T$.
\end{claim}
\begin{proof}
Fix $c\in T$, and let $u\to v$ be the edge of $P$ with colour $c$. By \eqref{eq:both}, we may replace $uv$ by $av$ with colour $p$. The resulting path $P'=uPa\,vPb$ has endpoints $u,b$ and unused colour $c$. Its uncoloured edge is still $e$. The edge $a\to v$ of $P'$ has colour $p$, which is in $[n-1]\setminus(\C(e)\cup\{c\})$. Applying \eqref{eq:both} to this edge on $P'$ gives $uv\in E_c$ and $ba\in E_c$. In particular, $c\in\C(ab)$. Since this holds for every $c\in T$ and $|\C(ab)|=m-1=|T|$, we have $\C(ab)=T$.

Return to $P$ and again delete $uv$. This time we add $ab$ with colour $c$, using the conclusion just proved. The new path $P''=uPa\,bPv$ has endpoints $u,v$ and the same unused colour $p$ as $P$. Applying the first assertion of the claim to $P''$ gives $\C(uv)=T$, as required.
\end{proof}

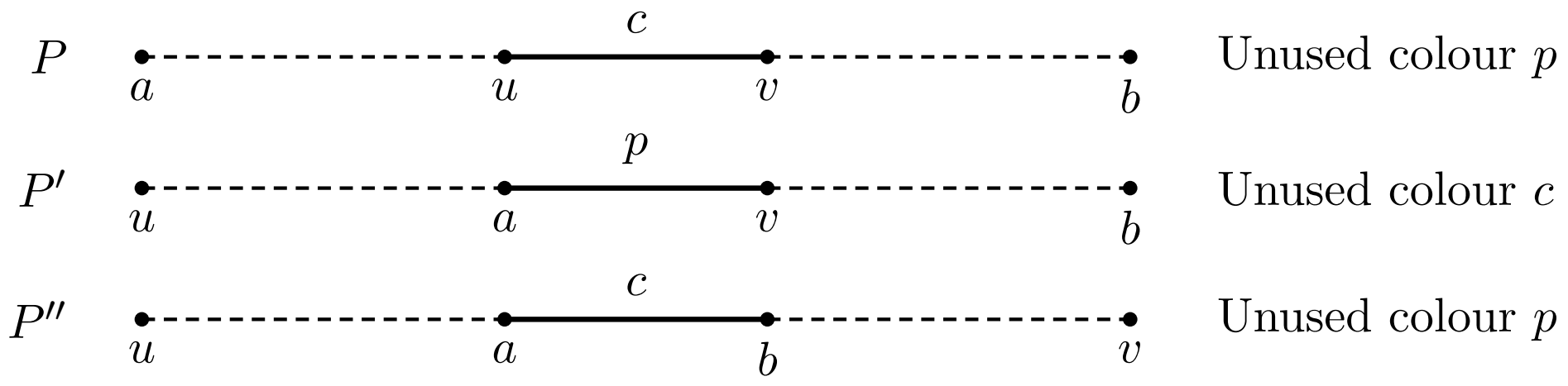
\begin{figure}[htbp]
\centering
\begin{tikzpicture}[x=1cm,y=1cm,every node/.style={font=\small}]
\foreach \i/\leftend/\midleft/\midright/\rightend/\pathname/\colourname/\unused in
 {0/a/u/v/b/P/c/p,1/u/a/v/b/{P'}/p/c,2/u/a/b/v/{P''}/c/p}{
 \begin{scope}[shift={(0,{-1.05*\i})}]
 \node[anchor=east] at (-.45,0) {$\pathname$};
 \draw[densely dashed,thick] (0,0)--(2.9,0) (5.0,0)--(7.9,0);
 \draw[very thick] (2.9,0)--(5.0,0) node[midway,above=1pt] {$\colourname$};
 \foreach \pos/\name in {0/\leftend,2.9/\midleft,5/\midright,7.9/\rightend}{
   \fill (\pos,0) circle (1.65pt) node[below=1pt] {$\name$};}
 \node[anchor=west] at (8.45,0) {Unused colour $\unused$};
 \end{scope}}
\end{tikzpicture}
\caption{The two replacements of $uv$ in Claim~\ref{cl:support}. Dashed lines represent subpaths of $P$.}
\label{fig:paths}
\end{figure}

Suppose that $m\ge3$. Fix $c\in T$ and let $P'$ be as in the proof of Claim~\ref{cl:support}. Since $|T|=m-1\ge2$, we can choose an edge $f$ of $P$ with colour in $T\setminus\{c\}$. By Claim~\ref{cl:support}, $\C(f)=T$. In $P'$ of Figure~\ref{fig:paths}, $f$ keeps its colour, even if its direction has been reversed. The new set of colours corresponding to $T$ is
\[
T'=[n-1]\setminus\bigl(\C(e)\cup\{c\}\bigr)
    =(T\setminus\{c\})\cup\{p\}.
\]
The colour of $f$ belongs to $T'$, so Claim~\ref{cl:support} applied to $P'$ gives $\C(f)=T'$. This is impossible since $p\in T'\setminus T$. Therefore $m=2$ and $n=4$. By Claim~\ref{cl:mult}, each graph is $1$-regular and every edge of $K_4$ occurs in exactly one member. This is precisely \ref{type:matching}.

It remains to pass from the maximal collection to the original one. In \ref{type:cliques}, the original graphs have no edges between $A$ and $B$. The degree sum estimate at the beginning of Case~1 forces both parts to induce complete graphs in each member. In \ref{type:independent}, $I$ is still independent in each original graph. Each vertex of $I$ has degree at most $|H|$, and each pair of vertices of $I$ has degree sum at least $n-2=2|H|$. Thus all edges between $H$ and $I$ were present in every original graph. In \ref{type:matching}, deleting an edge from a perfect matching would leave two isolated vertices, whose degree sum is $0<2$. Hence the original collection also has the required form. This completes the proof of Theorem~\ref{thm:path}.
\end{proof}

\section{Proof of Theorem \ref{thm:connected}}\label{sec:connected}

\begin{proof}
For $n=2,3$ every member is complete, since a nonadjacent pair would have degree sum at most $2(n-2)<n$. Let $n\ge4$. Fix distinct vertices $x,y$, put $U=V\setminus\{x,y\}$ and write $G$ for the union graph. We first show that the two exceptions are precisely the cases in which $G[U]$ has no Hamiltonian path.

In \ref{hc:cut}, $G[U]$ is disconnected. In \ref{hc:ind}, a path through $U$ would have to separate the $n/2$ vertices of $Y$ by at least $n/2-1$ vertices of $X\setminus\{x,y\}$, whereas only $n/2-2$ are available. Thus neither case permits a Hamiltonian path from $x$ to $y$ even in $G$. Both meet the degree sum condition. In \ref{hc:cut} the only other possible nonedge is $xy$, with degree sum $2(n-2)\ge n$ if absent. In \ref{hc:ind} each vertex has degree at least $n/2$.

Conversely, put $m=n-2$. A nonadjacent pair in $G_i[U]$ loses at most four from its degree sum upon deletion of $x,y$. Thus $\sigma_2(G_i[U])\ge n-4=m-2$, and the same holds for $G[U]$. If $G[U]$ has no Hamiltonian path, apply Theorem~\ref{thm:path} to $m-1$ identical copies of $G[U]$. The three distinct perfect matchings cannot occur. If $G[U]=K_A\cup K_B$, then for each $a\in A$, $b\in B$ and each $i$,
\[
 n\le d_i(a)+d_i(b)\le (|A|+1)+(|B|+1)=n.
\]
Equality for every such pair gives \ref{hc:cut}. Otherwise $m$ is even and $G[U]$ has an independent set $Y$ of size $(m+2)/2=n/2$. Each vertex of $Y$ has degree at most $n/2$ in each $G_i$. As each pair in $Y$ has degree sum at least $n$, all these degrees equal $n/2$. This gives \ref{hc:ind} with $X=V\setminus Y$.

It remains to prove that if $G[U]$ has a Hamiltonian path, then $\G$ has a rainbow Hamiltonian path from $x$ to $y$. Suppose otherwise. Add edges to the members, one edge in one member at a time, as long as the required rainbow path is still absent. The degree sum condition is preserved, and the union on $U$ still has a Hamiltonian path. Continue to denote the resulting collection and its union by $\G$ and $G$. Put $e_0=xy$. A Hamiltonian path with endpoints $x,y$ cannot use $e_0$, so $e_0$ is now a common edge. Equivalently, we seek a Hamiltonian cycle of $K_V$ containing $e_0$ on which all edges except $e_0$ have distinct colours. We keep $e_0$ uncoloured.

For each $ab\ne e_0$ which is not common, choose $i$ with $ab\notin E_i$. Adding $ab$ to $G_i$ gives a rainbow Hamiltonian path from $x$ to $y$, and that path must use $ab$ in colour $i$. Add $e_0$ and delete $ab$. We obtain a Hamiltonian path of $K_V$ with endpoints $a,b$ containing $e_0$, with its other $n-2$ edges coloured distinctly. This colouring is valid in the maximal collection since the only edge just added has been deleted.

\begin{claim}\label{cl:access}
For each $z\in\{x,y\}$ there is a rainbow path spanning $U$ with an endpoint adjacent to $z$ in $G$.
\end{claim}
\begin{proof}
First choose a Hamiltonian path in $G[U]$ and choose one colour on each of its $m-1$ edges, allowing repetitions for the moment. Extend the set of chosen colours to a set of $m-1$ colours. The union of the corresponding graphs on $U$ has a Hamiltonian path, so the first two exceptions in Theorem~\ref{thm:path} are impossible. The only remaining exception is $m=4$ and three distinct perfect matchings. In this case $n-1=5$, so we can choose a fourth member and restrict it to $U$. If it equals one of the three matchings, keep that matching and a different one together with the fourth member. Otherwise keep two of the three together with the fourth member. The two different matchings form a $4$-cycle, while the new triple cannot consist of three distinct perfect matchings. Theorem~\ref{thm:path} now gives a rainbow path spanning $U$ in all cases.

Put $D=N_G(z)\cap U$. Suppose no endpoint of such a path belongs to $D$. Direct one such path from $a$ to $b$ and choose an unused colour $i$. For each neighbour $v$ of $a$ in $G_i[U]$, let $u$ precede $v$. Replacing $uv$ by $av$ in colour $i$ produces another rainbow path on $U$ with endpoints $u,b$, so $u\notin D$. These predecessors are distinct and none is $b$. Since $b\notin D$, we obtain $d_{G_i[U]}(a)\le m-|D|-1$. Also $az\notin E_i$, so $a$ has at most one neighbour outside $U$. Consequently,
\[
 d_i(a)+d_i(z)\le (m-|D|-1)+1+(|D|+1)=n-1,
\]
a contradiction.
\end{proof}

\subsection{Reserving colours}

Let $P$ be a Hamiltonian path in $K_V$ with end vertices $a,b$ and $e_0\in E(P)$. If we assign distinct colours to the $n-2$ edges of $E(P)\setminus\{e_0\}$, then only one colour remains unused. To obtain a Hamiltonian cycle by deleting an edge $uv$ of $P$ and adding $av$ and $bu$, we may need two distinct colours. We therefore leave a set of edges uncoloured and reserve colours for these edges as follows.

Choose a nonempty set $F\subseteq E(P)\setminus\{e_0\}$. We call the edges of $F$ \emph{reserved edges} and the edges of $E(P)\setminus(F\cup\{e_0\})$ \emph{ordinary edges}. Assign distinct colours to the ordinary edges. Let $L$ be a set of colours disjoint from the colours of the ordinary edges such that
\begin{equation}\label{eq:reserve}
 |L|=|F|-1
 \quad\text{and}\quad
F\setminus\{e\}\text{ can be coloured with }L\text{ for each }e\in F.
\end{equation}
The assignment of the colours in $L$ may depend on the edge $e$ omitted. We call $P,F,L$, together with the colouring of the ordinary edges, a \emph{configuration}. A colour is \emph{free} if it is neither assigned to an ordinary edge nor in $L$. Each configuration has exactly
\[
 (n-1)-(n-2-|F|)-(|F|-1)=2
\]
free colours. Let $S=\bigcup_{e\in F}\C(e)$. Every colour of $L$ is used in a colouring in \eqref{eq:reserve}, so $L\subseteq S$.

We shall repeatedly use the following consequence of \eqref{eq:reserve}. If $c\in S\setminus L$, then $F$ can be coloured with $L\cup\{c\}$. Indeed, choose $e\in F$ with $c\in\C(e)$, give $e$ colour $c$ and use $L$ on $F\setminus\{e\}$. In particular, when an ordinary edge whose colour lies in $S$ is deleted, its former colour together with $L$ suffices to colour $F$.

Write $T=S\setminus L$, so $|T|=|S|-|F|+1$. We first show that a common edge yields a configuration with one of two properties. We shall then maximize $|T|$ and use the degree sums to prove that a maximal configuration has just one reserved edge and that this edge is common. For such a configuration $T=[n-1]$, and the equality conditions in the same degree counts will exclude both properties.

\begin{claim}\label{cl:commonHC}
If there is a common edge other than $e_0$, there is a configuration with $F$ consisting of a single common edge in which at least one of the following holds.
\begin{enumerate}[label=(\alph*)]
\item $e_0$ is an end edge of $P$.
\item Directing $P$ from $a$ to $b$, there is an edge $u\to v$ other than $e_0$ for which both $av$ and $bu$ belong to $G$.
\end{enumerate}
\end{claim}
\begin{proof}
Suppose first that $az$ is common, $z\in U$, and there is an edge $ab$ of $G$ incident with $a$ which is not common. Here $a$ may belong to $U$ or to $\{x,y\}$. By maximality of the collection, there is a path $P$ from $a$ to $b$ as constructed above, containing $e_0$ with all other edges coloured distinctly. If $az$ lies on $P$, erase its colour and take $F=\{az\}$, $L=\emptyset$. At an end edge other than $e_0$, the two edges tested in (b) are that end edge itself and $ab$, both in $G$. If $az$ does not lie on $P$, let $u$ precede $z$. Since $z\in U$, $uz\ne e_0$. Delete $uz$ and insert $az$ as the only reserved edge. The resulting path $uPa\,zPb$ has endpoints $u,b$, and at $a\to z$ the two edges in (b) are $uz$ and $ba$. Both belong to $G$.

We may therefore assume that whenever $az$ is common and $z\in U$, every edge of $G$ incident with $a$ is common. If there is a common edge from a vertex $w\in\{x,y\}$ to $U$, all edges from $w$ to $U$ in $G$ are common. By Claim~\ref{cl:access}, take a rainbow path spanning $U$ with an endpoint adjacent to $w$ in $G$. Attach $w$ by this common edge, reserve it and append $e_0$. This gives (a).

Otherwise a common edge lies inside $U$. By the preceding assumption, all edges of $G[U]$ incident with either of its endpoints are common. Repeating along paths in the connected graph $G[U]$ shows that every edge of $G[U]$ is common. Take the path of Claim~\ref{cl:access} for $x$, erase its colours, attach $x$ at the indicated endpoint with a colour available on the joining edge and append $e_0$. Reserve one edge of the path on $U$ and give its remaining edges distinct colours different from the colour used to attach $x$. This is possible since all the edges on $U$ used here are common. Again (a) holds.
\end{proof}

For each noncommon pair $g\ne e_0$, the construction before Claim~\ref{cl:access} gives a path with endpoints the two vertices of $g$. Add $g$ uncoloured and delete one coloured edge. Taking $F=\{g\}$, $L=\emptyset$ gives a configuration with $|T|=r(g)$. If a common edge other than $e_0$ exists, Claim~\ref{cl:commonHC} gives a configuration with $|T|=n-1$.

Choose a configuration maximizing $|T|$ and, subject to this, maximizing $|S|$. Call each such configuration \emph{maximal}. We have
\begin{equation}\label{eq:slack}
 r(e)\le |T|\quad (e\ne e_0),\qquad |T|\ge\lceil n/2\rceil .
\end{equation}
Indeed, the first assertion follows from the preceding paragraph. For the second let $M=\binom n2$. By Lemma~\ref{lem:bound} with $s=n$,
\[
 (M-1)|T|\ge\sum_{e\ne e_0}r(e)
 \ge(n-1)\left(\frac{n^2}{4}-1\right)
 =\frac{n-1}{2}(M-1)+\frac{(n-1)(n-2)}4.
\]
Thus $|T|>(n-1)/2$. Maximality depends only on $F$, since $S$ is determined by $F$ and $|L|=|F|-1$. In particular, we may change $L$ as well as the path and its colouring, provided we keep $F$ and obtain a configuration.

For each maximal configuration under consideration, direct its path $P$ from $a$ to $b$. When we rotate $P$ at an ordinary edge $u\to v$, we can give the new edge $av$ or $bu$ a free colour that it admits. This makes the former colour of $uv$ free and keeps $e_0,F,L$ unchanged. If $av$ already lies on $P$, then $u=a$ and $av=uv$. Similarly, if $bu$ lies on $P$, then $v=b$ and $bu=uv$. These operations simply recolour $uv$.

\begin{claim}\label{cl:enlarge}
Let $h$ be a free colour in $S$ and let $q\in[n-1]\setminus S$. For every directed ordinary edge $u\to v$ of a maximal configuration,
\[
 \{uv,av,bu\}\cap E_h\cap E_q=\emptyset.
\]
\end{claim}
\begin{proof}
Suppose that there is an edge $z$ in this intersection. Replace $uv$ by $z$, leaving $z$ uncoloured. If $z=uv$, we only erase its colour. Otherwise, we obtain a Hamiltonian path by a rotation. The edge $z$ belongs to neither $F$ nor $\{e_0\}$, since the only edge of $P$ that $z$ could equal is the ordinary edge $uv$. Set
\[
F'=F\cup\{z\}\quad\text{and}\quad L'=L\cup\{h\}.
\]
The ordinary edges retained from $P$ keep their colours. Since $h$ was free, these colours are disjoint from $L'$, and $|L'|=|F'|-1$.

If $z$ is omitted from $F'$, we can colour $F$ with $L\cup\{h\}$ since $h\in S\setminus L$. If an edge $e\in F$ is omitted instead, we give $z$ colour $h$ and colour $F\setminus\{e\}$ with $L$ by \eqref{eq:reserve}. Thus \eqref{eq:reserve} holds for $F',L'$. Since $q\in\C(z)\setminus S$, the new set $S'$ contains $S\cup\{q\}$. Consequently,
\[
 |S'|-|F'|\ge (|S|+1)-(|F|+1)=|S|-|F|.
\]
Thus $|T'|=|S'|-|F'|+1\ge|T|$ and $|S'|>|S|$, a contradiction. Notice that $q$ need not be free. We only used $q\in\C(z)$ to enlarge $S$ and did not assign $q$ to $z$.
\end{proof}

For two distinct colours $i,j$ and a directed edge $u\to v$ of $P$, put
\[
 w_{i,j}(uv)=\chi_i(av)+\chi_j(av)+\chi_i(bu)+\chi_j(bu).
\]
We call this the weight of $u\to v$ with respect to $i,j$. It counts the pairs $(e,c)$ with $e\in\{av,bu\}$, $c\in\{i,j\}$ and $e\in E_c$. By \eqref{eq:count},
\begin{equation}\label{eq:weight}
 \sum_{u\to v\text{ on }P}w_{i,j}(uv)=d_i(a)+d_i(b)+d_j(a)+d_j(b).
\end{equation}
If $w_{i,j}(uv)\ge3$, then one of $av,bu$ admits both colours and the other admits at least one. We can therefore assign distinct colours from $\{i,j\}$ to $av$ and $bu$.

\begin{claim}\label{cl:mixed}
Suppose that the two free colours of a maximal configuration are $h\in S$ and $q\notin S$. Then
\begin{equation}\label{eq:mixed}
 ab\in E_h\quad\text{and}\quad d_h(a)+d_h(b)\le n.
\end{equation}
\end{claim}
\begin{proof}
If $ab\in E_q$, we can add $ab$ with colour $q$ and colour $F$ with $L\cup\{h\}$. This gives a Hamiltonian cycle on which all the edges except $e_0$ have distinct colours, a contradiction. Hence $ab\notin E_q$.

For an ordinary edge $uv$, Claim~\ref{cl:enlarge} implies that each of $av$ and $bu$ admits at most one of $h,q$. Thus $w_{h,q}(uv)\le2$. Consider next $uv\in F$. If $uv$ is an end edge, the two edges under consideration are $uv$ and $ab$. Neither belongs to $E_q$, since $q\notin S$ and $ab\notin E_q$. Hence $w_{h,q}(uv)\le2$. If $uv$ is an internal edge and $w_{h,q}(uv)\ge3$, delete $uv$ and use $h,q$ in a suitable order on $av,bu$. The resulting Hamiltonian cycle contains $e_0$. By \eqref{eq:reserve}, $L$ colours the remaining edges of $F$, so this again contradicts our assumption.

Thus only $e_0$ can contribute more than two to \eqref{eq:weight}, and its contribution is at most four. It follows that
\[
 d_h(a)+d_h(b)+d_q(a)+d_q(b)\le 2(n-2)+4=2n.
\]
Since $ab\notin E_q$, we have $d_q(a)+d_q(b)\ge n$, whence $d_h(a)+d_h(b)\le n$. If $ab\notin E_h$, the last sum is at least $n$. Equality must then hold throughout, and each edge other than $e_0$ must have weight two. At an end edge other than $e_0$ the two edges counted are the end edge itself and $ab$. The former admits at most one of $h,q$ by Claim~\ref{cl:enlarge} if ordinary and by $q\notin S$ if reserved. The latter admits neither. This contradicts weight two and proves $ab\in E_h$.
\end{proof}

\begin{claim}\label{cl:free}
There is a maximal configuration in which both free colours belong to $S$.
\end{claim}
\begin{proof}
Suppose first that both free colours lie outside $S$, and let $q$ be one of them. There are $|T|$ ordinary edges with colours in $S$. If $ab\in E_q$, add $ab$ in colour $q$ and delete one of these edges. Otherwise, $d_q(a)+d_q(b)\ge n$, and the other $n-1-|T|$ edges of $P$ contribute at most $2(n-1-|T|)<n$ to \eqref{eq:count}. Thus at one of the indicated ordinary edges a rotation in colour $q$ is possible. Either operation releases a colour in $S$.

Suppose now that no maximal configuration has both free colours in $S$. Consider one with free colours $h\in S$ and $q\notin S$. Let $D$ consist of its $|T|-1$ ordinary edges with colours in $S$. For each $u\to v$ in $D$, neither $av$ nor $bu$ admits $q$, since a rotation would release a second colour in $S$. By Claim~\ref{cl:mixed} we have $ab\in E_h$ and, as seen in its proof, $ab\notin E_q$. Thus
\[
 n\le d_q(a)+d_q(b)\le 2(n-1-|D|)=2(n-|T|)\le n.
\]
Every edge outside $D$ must contribute two. As $ab\notin E_q$, neither end edge can do so. Hence both end edges belong to $D$. This holds for every maximal configuration with exactly one free colour in $S$.

Since $e_0\notin D$, some edge of $D$ is consecutive on $P$ with an edge outside $D$. Add $ab$ in colour $h$ and delete this edge of $D$. Its former colour and $q$ are now free. The neighbouring edge outside $D$ has become an end edge and is still either $e_0$, a reserved edge or an ordinary edge with colour outside $S$. This contradicts the preceding paragraph.
\end{proof}

\subsection{The weight of an edge}

Suppose that both free colours belong to $S$. If we delete an ordinary edge whose colour is outside $S$ and use both free colours to form a cycle, there may be too few colours left for the edges of $F$. The following claim gives an upper bound on the weight of each edge other than $e_0$.

\begin{claim}\label{cl:nohigh}
Let $P$ be the path of a maximal configuration with both free colours $h,p$ in $S$. Direct $P$ from $a$ to $b$. Then $w_{h,p}(uv)\le2$ for each directed edge $u\to v$ other than $e_0$.
\end{claim}
\begin{proof}
We first record the restrictions on a possible violation. Since $h,p$ are free and belong to $S$, we have $ab\notin E_h\cup E_p$. Indeed, either colour on $ab$ would allow us to colour $F$ with $L$ and the other colour. If $uv\ne e_0$ has weight at least three, then $uv$ is internal and we can assign $h,p$ in some order to $av,bu$. If $uv\in F$, use $L$ on $F\setminus\{uv\}$. If $uv$ is ordinary with colour $c\in S$, use $L\cup\{c\}$ on $F$. In both cases we can delete $uv$ and add $av,bu$ to obtain the desired cycle. Thus $uv$ is ordinary and its colour, say $q$, lies outside $S$.

For every ordinary edge $uv$ of colour $q\notin S$, if $av\in E_h$, rotate at $uv$ by adding $av$ in colour $h$. The new path has endpoints $u,b$ and free colours $p,q$. By \eqref{eq:mixed} of Claim~\ref{cl:mixed}, $bu\in E_p$. The converse follows by rotating with $bu$ in colour $p$. Interchanging $h,p$ gives
\begin{equation}\label{eq:outsidepair}
 av\in E_h\ \Longleftrightarrow\ bu\in E_p,\qquad
 av\in E_p\ \Longleftrightarrow\ bu\in E_h.
\end{equation}
In particular, a weight of at least three at an edge other than $e_0$ must equal four.

Suppose now that $uv\ne e_0$ has weight four. Thus $av,bu\in E_h\cap E_p$. Replacing $uv$ by $av$ or $bu$ in colour $h$ gives the two paths
\[
P_1=uPa\,vPb,\qquad P_2=aPu\,bPv,
\]
respectively, with free colours $p,q$. By Claim~\ref{cl:mixed},
\[
 d_p(u)+d_p(b)\le n,\qquad d_p(a)+d_p(v)\le n.
\]
On the other hand, $uv\notin E_p$ by Claim~\ref{cl:enlarge} since $uv\in E_q$, and $ab\notin E_p$. Hence $d_p(u)+d_p(v)\ge n$ and $d_p(a)+d_p(b)\ge n$. Summing shows that all four inequalities are equalities. On each of $P_1,P_2$ the endpoints are nonadjacent in $G_q$, since otherwise colour $q$ would close the path and $L\cup\{p\}$ would colour $F$. Thus the sum in \eqref{eq:weight} for $p,q$ is at least $2n$ on each path. The proof of Claim~\ref{cl:mixed} bounds this sum by $2(n-2)+4=2n$, with every edge other than $e_0$ contributing at most two. Consequently, on both paths $e_0$ has weight four and every other edge has weight two. In particular, $e_0$ is internal on each path. At an end edge one of the two edges counted joins the endpoints and hence misses $q$. The same conclusion holds with $h,q$ in place of $p,q$ if the new edge on each path is given colour $p$ instead of $h$.

Consider the edge $a\to v$ of $P_1$. The two edges counted at this position are $uv,ba$. Both miss $p$, and $uv\in E_q$. The weight two therefore implies $ab\in E_q$. In particular,
\[
P_3=uPa\,bPv
\]
with $ab$ in colour $q$ is another maximal configuration with free colours $h,p$. Its edge $a\to b$ has weight four, since the two edges counted there are $ub,va$.

Write $e_0=s\to t$ in the direction of $P$. When $e_0$ precedes $uv$, it occurs as $t\to s$ on $P_1$ and $s\to t$ on $P_2$. The edges counted at $e_0$ are then $us,bt$ on $P_1$ and $at,vs$ on $P_2$. When $e_0$ follows $uv$, it occurs as $s\to t$ on $P_1$ and $t\to s$ on $P_2$. Thus the weight four on these two paths gives
\begin{equation}\label{eq:anchorhigh}
 \begin{cases}
 at,bt,us,vs\in E_h\cap E_p\cap E_q,&\text{if }e_0\text{ precedes }uv,\\
 as,bs,ut,vt\in E_h\cap E_p\cap E_q,&\text{if }e_0\text{ follows }uv.
 \end{cases}
\end{equation}
The same four edges occur when we use $P_3$ and its edge $ab$ of weight four. Indeed, both subpaths of $P$ on either side of $uv$ are reversed in $P_3$, and the roles of the pair $a,b$ and the pair $u,v$ are interchanged. None of the four edges in \eqref{eq:anchorhigh} equals $e_0$. For example, if $e_0$ precedes $uv$, then $a\ne s$ and $u\ne t$ since $e_0$ is internal on both $P_1$ and $P_2$, while $b,v$ lie on the other side of $uv$.

We need one more consequence of the equalities on $P_1$ and $P_2$. For each ordinary edge $i\to j$ of $P$ preceding $uv$, the edges counted at the corresponding position are $ui,bj$ on $P_1$ and $aj,vi$ on $P_2$. By Claim~\ref{cl:enlarge}, neither of the two edges at an ordinary position can belong to both $E_p$ and $E_q$. Since their total weight is two, each belongs to exactly one of $E_p,E_q$. Repeating with free colours $h,q$ shows that
\begin{equation}\label{eq:types}
 \chi_h(e)=\chi_p(e)=1-\chi_q(e)
 \qquad(e\in\{aj,vi,bj,ui\}).
\end{equation}
For each ordinary edge following $uv$ the same argument applies after reversing $P$. In particular, if a path with both free colours in $S$ has an edge of weight four other than $e_0$, then at every other ordinary edge at least one of the two edges counted there has equal indicators in the two free colours. For an edge preceding $uv$ one may take $aj$ in \eqref{eq:types}, and for an edge following $uv$ one may take $bi$ by reversing $P$.

We show that the four edges in \eqref{eq:anchorhigh} belong to $E_c$ for each $c\in T\setminus\{h,p\}$. Such a colour $c$ occurs on an ordinary edge $i\to j$. We may assume that $ij$ precedes $uv$ by reversing $P$ if necessary. Reversal merely reverses the direction of $e_0$ and interchanges the first and second lines of \eqref{eq:anchorhigh} without changing the four edges in question.

In each of the pairs $\{aj,vi\}$ and $\{bj,ui\}$, both edges belong to $E_h\cap E_p$ or both belong to $E_q$. Indeed, by \eqref{eq:types}, if they were of different types, we could delete $ij$ from $P_2$ or $P_1$, respectively, assign $p,q$ to the two edges and colour $F$ with $L\cup\{c\}$. This closes the path while retaining $e_0$, a contradiction. For completeness, suppose $ij$ is an end edge on the path in question and the two edges are of different types. One of them joins the endpoints of that path and so misses $q$. Hence the other edge, which is $ij$ itself, admits $q$. Recolour $ij$ with $q$, use $p$ on the pair of endpoints and again use $L\cup\{c\}$ on $F$.

If $ij$ admits $h$ or $p$, recolour it with such a colour. The other free colour still belongs to both $av$ and $bu$, so \eqref{eq:outsidepair} implies that both edges admit the newly free colour $c$ as well. Thus $uv$ still has weight four and \eqref{eq:anchorhigh} gives the desired conclusion.

Suppose that $aj,vi\in E_h\cap E_p$. Replace $ij$ by $aj$ in colour $h$. The new path $iPa\,jPb$ has free colours $c,p$. At $uv$ the two edges $iv,bu$ both admit $p$, hence by \eqref{eq:outsidepair} both admit $c$. This is another edge of weight four. Applying \eqref{eq:types} to the ordinary edge $a\to j$ preceding it, with the new initial vertex $i$, gives $\chi_c(ij)=\chi_p(ij)$. Since $ij\in E_c$, it follows that $ij\in E_p$, reducing to the preceding paragraph. If $bj,ui\in E_h\cap E_p$, apply the same argument to $P_3$, where $j\to i$ precedes $a\to b$ and the corresponding pair is $\{ui,bj\}$. Again $ij$ admits a free colour.

It remains to consider
\begin{equation}\label{eq:remaining}
 aj,vi,bj,ui\in E_q,\qquad ij\notin E_h\cup E_p.
\end{equation}
Figure~\ref{fig:HCrot} records the paths used below. Each row is read from left to right. The labels on the two solid edges are their assigned colours. In $P_1$ and $P_2$ we use $h$ on the inserted edge.

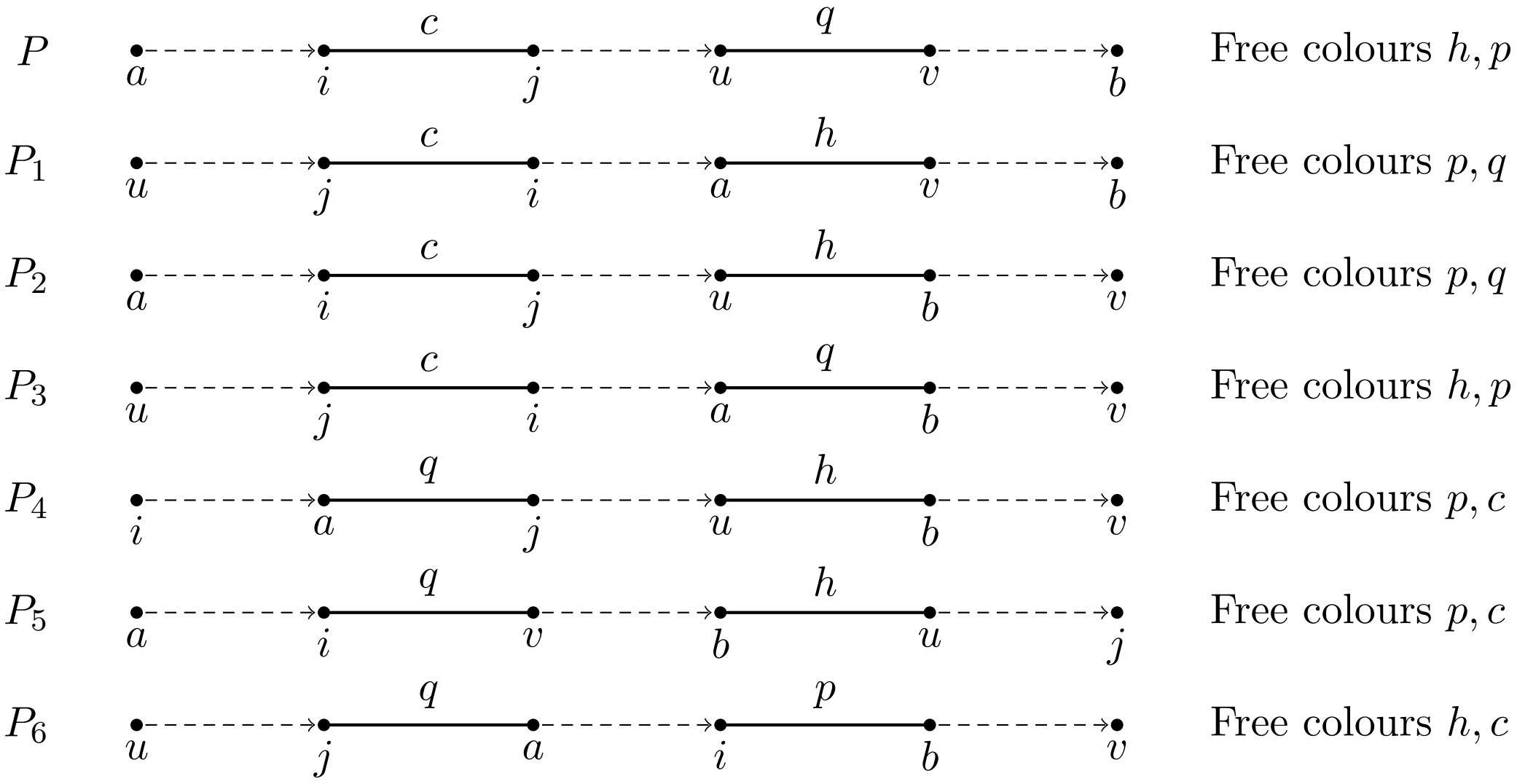
\begin{figure}[htbp]
\centering
\begin{tikzpicture}[x=1cm,y=1cm,every node/.style={font=\small}]
\foreach \r/\name/\aa/\bb/\cc/\dd/\ee/\ff/\ca/\cb/\fr/\sc in
 {0/P/a/i/j/u/v/b/c/q/h/p,1/P_1/u/j/i/a/v/b/c/h/p/q,2/P_2/a/i/j/u/b/v/c/h/p/q,3/P_3/u/j/i/a/b/v/c/q/h/p,4/P_4/i/a/j/u/b/v/q/h/p/c,5/P_5/a/i/v/b/u/j/q/h/p/c,6/P_6/u/j/a/i/b/v/q/p/h/c}{
 \begin{scope}[shift={(0,{-1.02*\r})}]
 \node[anchor=east] at (-.65,0) {$\name$};
 \foreach \u/\v in {0/1.7,3.6/5.3,7.2/8.9}
   {\draw[densely dashed,->] (\u+.08,0)--(\v-.08,0);}
 \draw[thick] (1.7,0)--node[above=0pt] {$\ca$} (3.6,0);
 \draw[thick] (5.3,0)--node[above=0pt] {$\cb$} (7.2,0);
 \foreach \pos/\letter in {0/\aa,1.7/\bb,3.6/\cc,5.3/\dd,7.2/\ee,8.9/\ff}{
  \fill (\pos,0) circle(1.6pt) node[below=0pt] {$\letter$};}
 \node[anchor=west] at (9.6,0) {Free colours $\fr,\sc$};
 \end{scope}}
\end{tikzpicture}
\caption{The paths in \eqref{eq:remaining}. Dashed arrows indicate subpaths of $P$.}
\label{fig:HCrot}
\end{figure}

Under \eqref{eq:remaining}, $i\ne a$ and $j\ne u$, since otherwise $vi=va$ or $bj=bu$ would belong to both $E_p$ and $E_q$, contrary to \eqref{eq:types}. Start with $P_2=aPu\,bPv$, where $bu$ is coloured $h$. Delete $ij$ and add either $aj$ or $vi$ in colour $q$. The two resulting paths are
\[
P_4=iPa\,jPu\,bPv,\qquad P_5=aPi\,vPb\,uPj,
\]
with free colours $p,c$. On $P_4$ the two edges counted at $a\to j$ are $ij,va$. The first admits $c$ but not $p$, and the second admits $p$. If the second also admitted $c$, \eqref{eq:outsidepair} would force $ij\in E_p$. Thus each of $ij,va$ admits exactly one of $p,c$. Likewise on $P_5$, at the edge $i\to v$, the two edges counted are $av,ji$, and each admits exactly one of $p,c$.

Neither $P_4$ nor $P_5$ has an edge of weight four other than $e_0$. Indeed, the edge of colour $q$ just considered has weight two, and a different edge of weight four would force equal indicators in $p,c$ on at least one of the two edges counted at this $q$-coloured edge, by the observation following \eqref{eq:types}. We have already shown that weight three is impossible. As the two free colours are in $S$, the endpoints are nonadjacent in both corresponding graphs. Hence \eqref{eq:weight} has sum at least $2n$ and at most $2(n-2)+4=2n$. Every edge other than $e_0$ therefore has weight two on both paths.

At $u\to b$ on $P_4$ the two edges counted are $ib,vu$. Since $vu\in E_q$, Claim~\ref{cl:enlarge} excludes both $p,c$ on $vu$. Thus $ib\in E_p\cap E_c$. At $b\to u$ on $P_5$ the edges counted are $au,jb$. Since $jb\in E_q$, the same reasoning gives $au\in E_p\cap E_c$. Starting instead with $bu$ in colour $p$ gives the same conclusions with $h$ in place of $p$. In particular $au\in E_h\cap E_c$.

Return to $P_4$ with $ub$ coloured $h$. Replace $ub$ by $ib$ in colour $p$ to obtain
\[
P_6=uPj\,aPi\,bPv
\]
with free colours $h,c$. At the edge $j\to a$ of colour $q$, the edge $ua$ admits both $h,c$. By \eqref{eq:outsidepair}, $vj$ also admits both, so $ja$ has weight four. We now apply \eqref{eq:anchorhigh} to $P_6$. The following table specifies the direction and position of $e_0$ on $P_6$ for each possible location on $P$, and lists the resulting edges of $G_c$.
\[
\begin{array}{c|c|c}
 \text{Location on }P &\text{Position on }P_6&\text{Edges in }E_c\\ \hline
 aPi &s\to t\text{ after }ja &us,vs,jt,at\\
 jPu &t\to s\text{ before }ja&us,vs,jt,at\\
 vPb &t\to s\text{ after }ja&ut,vt,js,as
\end{array}
\]
Thus the three edges in \eqref{eq:anchorhigh} incident with $a,u,v$, respectively, belong to $E_c$. To obtain the fourth edge, repeat this argument on $P_3=uPa\,bPv$ with the edge $ab$ of weight four. The edge $j\to i$ precedes $ab$, and the four edges in \eqref{eq:remaining} are unchanged as a set. This time we obtain the three incidences at $u,a,b$. Together these give all four edges, as claimed.

We have shown that each of the four edges in \eqref{eq:anchorhigh} admits every colour in $T$ and also $q\notin S$. Its multiplicity is at least $|T|+1$, contrary to the bound $r(e)\le|T|$ for $e\ne e_0$.
\end{proof}

\subsection{Equality in the degree sums}

Fix a maximal configuration with both free colours $h,p$ in $S$, as in Claim~\ref{cl:free}. We have $ab\notin E_h\cup E_p$. By Claim~\ref{cl:nohigh},
\[
 2n\le d_h(a)+d_h(b)+d_p(a)+d_p(b)
 =\sum_{u\to v\text{ on }P}w_{h,p}(uv)
 \le 2(n-2)+4=2n.
\]
Thus
\begin{equation}\label{eq:exact}
 w_{h,p}(e_0)=4,\qquad w_{h,p}(uv)=2\quad(uv\ne e_0).
\end{equation}
In particular, $e_0$ is internal, since at an end edge one of the two edges being counted is $ab$. Both end edges admit both free colours. These conclusions hold for every maximal configuration with both free colours in $S$.

The equality $w_{h,p}(uv)=2$ alone allows both $av$ and $bu$ to admit $h$ and neither to admit $p$. We rule out this possibility by finding a third colour.

\begin{claim}\label{cl:threefree}
There exists $c\in S\setminus\{h,p\}$ such that each pair from $\{h,p,c\}$ can be made free while keeping $P$ and $F$ fixed.
\end{claim}
\begin{proof}
If an end edge is ordinary, its colour $c$ lies in $S$ by Claim~\ref{cl:enlarge}, since the edge admits $h$. Recolour this edge with $h$ or $p$ to obtain the other two pairs.

Suppose that the two end edges $f,g$ both belong to $F$. For $A\subseteq F$ put
\[
N_L(A)=L\cap\bigcup_{e\in A}\C(e).
\]
By \eqref{eq:reserve}, $|N_L(A)|\ge |A|$ for each proper subset $A$ of $F$, since we can omit an edge outside $A$. Conversely these inequalities imply \eqref{eq:reserve} by Hall's marriage theorem applied to $F\setminus\{e\}$ and $L$ for each $e\in F$, as $|L|=|F|-1$. Here the bipartite graph joins $f\in F\setminus\{e\}$ to $i\in L$ precisely when $f\in E_i$. A matching covering $F\setminus\{e\}$ gives exactly the required colouring.

Choose a largest set $D\subseteq F\setminus\{f,g\}$ with $|N_L(D)|=|D|$. The empty set is allowed. Every $A\subseteq F\setminus\{f,g\}$ with $|N_L(A)|=|A|$ is contained in $D$. Indeed,
\[
 |A|+|D|=|N_L(A)|+|N_L(D)|
 \ge |N_L(A\cup D)|+|N_L(A\cap D)|
 \ge |A\cup D|+|A\cap D|=|A|+|D|.
\]
Here $N_L(A\cup D)=N_L(A)\cup N_L(D)$ and $N_L(A\cap D)\subseteq N_L(A)\cap N_L(D)$. Thus $A\cup D$ also gives equality and the choice of $D$ implies $A\subseteq D$.

Since $|N_L(D)|\le |F|-2$, choose $c\in L\setminus N_L(D)$. Replace $c$ in $L$ by $h$. For each proper subset of $F$ meeting $\{f,g\}$, the new colour $h$ compensates for the possible loss of $c$. A subset missing both end edges either had at least one extra colour or was contained in $D$ and hence did not use $c$. All the required inequalities persist. The same argument works with $p$ in place of $h$. These two changes give the free pairs $\{p,c\}$ and $\{h,c\}$, respectively, and preserve maximality since $F$ is unchanged.
\end{proof}

\begin{claim}\label{cl:binary}
We have $S=[n-1]$. For each $u\to v$ other than $e_0$, exactly one of $av,bu$ admits both free colours and the other admits neither.
\end{claim}
\begin{proof}
Choose $c$ as in Claim~\ref{cl:threefree}. At a fixed $u\to v$ other than $e_0$ put $b_i=\chi_i(av)+\chi_i(bu)$ for $i\in\{h,p,c\}$. Applying \eqref{eq:exact} to the three possible pairs gives
\[
 b_h+b_p=b_h+b_c=b_p+b_c=2.
\]
Consequently $b_h=b_p=b_c=1$. Two of the three colours must occur on the same one of $av,bu$. If $uv$ were ordinary with colour $q\notin S$, it would keep colour $q$ in all three configurations constructed in Claim~\ref{cl:threefree}. With those two colours free, \eqref{eq:outsidepair} forces each of them to occur also on the other edge, a contradiction. Thus no ordinary edge has colour outside $S$. As $L$ and both free colours are contained in $S$, this proves $S=[n-1]$.

It remains to see that $h,p$ occur on the same edge. At an end edge this follows from $ab\notin E_h\cup E_p$. At an internal edge, if they occur on different edges, delete $uv$ and add $av,bu$ in these two colours. If $uv\in F$, colour $F\setminus\{uv\}$ with $L$. If $uv$ is ordinary, use its former colour together with $L$ on $F$, since $S=[n-1]$. This gives the forbidden cycle.
\end{proof}

\begin{claim}\label{cl:allT}
Every ordinary edge has colour set exactly $T$, and $\C(ab)\cap T=\emptyset$. For every $u\to v$ other than $e_0$, one of $av,bu$ has colour set exactly $T$ and the other admits no colour in $T$.
\end{claim}
\begin{proof}
First we show that every ordinary edge $uv$ of colour $c$ admits both $h,p$. By Claim~\ref{cl:binary}, reversing $P$ if necessary, we have $av\in E_h\cap E_p$. Replace $uv$ by $av$ in colour $h$. The new path $uPa\,vPb$ has free colours $c,p$. At $a\to v$ the two edges counted are $uv,ba$. Since $uv\in E_c$, Claim~\ref{cl:binary} on the new path gives $uv\in E_p$. Using $p$ on $av$ instead gives $uv\in E_h$. This argument also covers $u=a$, when only the colour changes.

This holds for each maximal configuration under consideration. Hence we can exchange either free colour with the colour of each ordinary edge. Keeping $P,F,L$ fixed, we can make each pair in $T$ free. Indeed, to release two assigned colours, first recolour one of their edges with $h$ and then the other with $p$. The latter step is valid by the assertion just proved for the intervening configuration. It follows that $ab$ misses all of $T$, and that every ordinary edge admits all of $T$. By Claim~\ref{cl:binary}, fixing one colour in $T$ and pairing it in turn with each other colour shows that at each $uv\ne e_0$ the same one of $av,bu$ admits all of $T$ and the other admits none. Neither $av$ nor $bu$ can equal $e_0$, since $e_0$ is internal on $P$ and each of $av,bu$ meets an endpoint. Now \eqref{eq:slack} shows that each edge just proved to admit all of $T$ has colour set exactly $T$.
\end{proof}

\begin{claim}\label{cl:one}
$|F|=1$.
\end{claim}
\begin{proof}
For a set $A$ of edges write $\C(A)=\bigcup_{e\in A}\C(e)$. We first prove that
\begin{equation}\label{eq:strictHall}
 |\C(A)|\ge |A|+1\qquad(\emptyset\ne A\subseteq F).
\end{equation}
For $A=F$ this follows from $S=[n-1]$ and $|F|\le n-2$. For a nonempty proper subset $A$ of $F$, \eqref{eq:reserve} gives $|\C(A)\cap L|\ge |A|$. Suppose $|\C(A)|=|A|$. Then $\C(A)\subseteq L$. Whenever an edge of $F\setminus A$ is omitted, the edges of $A$ use precisely $\C(A)$. Fix one such colouring on $A$ and make these edges ordinary. With
\[
F'=F\setminus A,\qquad L'=L\setminus\C(A),
\]
we still have \eqref{eq:reserve}, by restricting the colouring for each omission in $F'$ to the remaining edges of $F'$. On the other hand, when an edge of $A$ is omitted from $F$, at most $|A|-1$ colours of $\C(A)$ are used on $A$, and every colour of $L$ is used. Thus at least one colour of $\C(A)$ occurs on $F'$. Also every colour in $T$ occurs on $F'$ since $\C(A)\subseteq L$. Hence $|\C(F')\setminus L'|\ge |T|+1$, contradicting maximality. This proves \eqref{eq:strictHall}.

We next show that each nonempty $B\subseteq E(P)\setminus\{e_0\}$ has at least $|B|+1$ available colours. This holds if $B\subseteq F$ by \eqref{eq:strictHall}, or if $F\subseteq B$ since $\C(F)=[n-1]$. Otherwise $B$ contains an ordinary edge and $A=B\cap F$ is a proper subset of $F$. By Claim~\ref{cl:allT}, $B$ admits all of $T$, and $A$ admits at least $|A|$ colours of $L$ by \eqref{eq:reserve}. There are just $|T|-2$ ordinary edges, so
\[
 |\C(B)|\ge |T|+|A|\ge |B|+2.
\]
Deleting one prescribed colour therefore leaves Hall's condition on $E(P)\setminus\{e_0\}$. If $ab$ admitted a colour, we could reserve it for $ab$ and colour all these edges with the remaining colours. Thus $\C(ab)=\emptyset$.

Suppose $L\ne\emptyset$ and choose $i\in L$. By Claim~\ref{cl:allT}, at each $uv\ne e_0$ one of the two edges counted in \eqref{eq:count} has colour set exactly $T$ and hence misses $i$. At each of the two end edges the other edge is $ab$ and also misses $i$. The edge $e_0$ contributes at most two. Consequently
\[
 d_i(a)+d_i(b)\le (n-4)+2=n-2,
\]
contradicting $ab\notin E_i$. Thus $L=\emptyset$, proving the claim.
\end{proof}

Claims~\ref{cl:binary} and~\ref{cl:one} give $S=[n-1]$ and $|F|=1$. The unique edge of $F$ is therefore a common edge other than $e_0$. Apply Claim~\ref{cl:commonHC}. The configuration it gives has $|S|=|T|=n-1$, so it too is maximal and both free colours belong to $S$. By \eqref{eq:exact}, $e_0$ cannot be an end edge. By Claim~\ref{cl:allT} with $T=[n-1]$, at each edge $u\to v$ other than $e_0$ one of $av,bu$ is absent from $G$. This excludes both alternatives of Claim~\ref{cl:commonHC}. The contradiction proves Theorem~\ref{thm:connected}.
\end{proof}

\subsection{Rainbow Hamiltonian cycles}

The following consequence of Theorem~\ref{thm:connected} answers the question of Bradshaw \cite{Bradshaw} and Li, Li and Li \cite{Li2023} formulated in \cite[Question 1.4]{LiLuo}. It also settles the case $k=0$ of \cite[Question 3.1]{LiLuo}.

\begin{corollary}\label{cor:cycle}
Let $n\ge3$ and let $\G=\{G_1,\dots,G_n\}$ be a collection of graphs of order $n$ on the same vertex set $V$. Suppose that $\sigma_2(G_i)\ge n$ for every $i\in[n]$. Then $\G$ contains a rainbow Hamiltonian cycle. Moreover, for $j\in[n]$ and $xy\in E(G_j)$, such a cycle can contain $xy$ in colour $j$ if and only if the other $n-1$ members satisfy neither \ref{hc:cut} nor \ref{hc:ind} of Theorem~\ref{thm:connected} for $x,y$.
\end{corollary}
\begin{proof}
Fix $j$. Deleting $xy$ of colour $j$ from a rainbow Hamiltonian cycle gives a rainbow Hamiltonian path from $x$ to $y$ in the remaining collection. Conversely, adding $xy$ in colour $j$ to such a path gives the desired cycle. This proves the second assertion by Theorem~\ref{thm:connected}.

The graph $G_j$ is connected, since two vertices in different components would have degree sum at most $n-2$. If the remaining collection is rainbow Hamiltonian connected, choose an edge of $G_j$ and apply the second assertion. Otherwise, fix a pair $x,y$ for which one of the two exceptions holds in the remaining collection.

In \ref{hc:cut}, connectedness of $G_j$ gives an edge between $\{x,y\}$ and $A\cup B$. By interchanging the names of the two vertices or of the two cliques if necessary, write this edge as $xa$ with $a\in A$. Start at $x$, visit the vertices of $A$ beginning with $a$, then visit $y$, go through the vertices of $B$ and return to $x$. Give $xa$ colour $j$. All the other edges of this cycle occur in each of the remaining members and hence can be coloured distinctly. This works also when one or both cliques have order one.

In \ref{hc:ind}, $G_j$ has an edge between $X$ and $Y$. List the two sets as $x_1,\dots,x_{n/2}$ and $y_1,\dots,y_{n/2}$ so that $x_1y_1$ is this edge. Give it colour $j$ on the cycle $x_1y_1x_2y_2\cdots x_{n/2}y_{n/2}x_1$. All other edges are again available in every remaining colour.
\end{proof}

The bound $n$ is sharp for each $n\ge3$. Take $n$ copies of the graph formed by two cliques of orders $2$ and $n-1$ sharing just one vertex. Each nonadjacent pair has degree sum $n-1$, but the common vertex is a cut vertex. If a coloured edge is prescribed, the bound $n+1$ suffices by Corollary~\ref{cor:connected}. For $n\ge4$ take $n$ copies of the graph in \ref{hc:cut} with $xy$ present. Its degree sum bound is $n$, but no Hamiltonian cycle contains $xy$.

\section{Proof of Theorem \ref{thm:pan}}\label{sec:pan}

\begin{proof}
Throughout this section, let $k=\lfloor n/2\rfloor$ and suppose that $n\ge4$ and
\begin{equation}\label{eq:pan}
 \sigma_2(G_i)\ge n+k-2\quad\text{for each }i\in[n-1].
\end{equation}
Let $G$ be the union graph of $\G$. We have
\begin{equation}\label{eq:delta}
 \delta(G_i)\ge k\quad\text{for each }i\in[n-1].
\end{equation}
In fact, if $v$ has a nonneighbour $w$ in $G_i$, then $d_i(w)\le n-2$ and $d_i(v)\ge n+k-2-(n-2)=k$. Otherwise $d_i(v)=n-1$.

We first check the four exceptions. In \ref{pan:four}, let $a,b$ be nonadjacent in $G$. A Hamiltonian path between the other two vertices would have to use $ab$. In \ref{pan:five}, deleting $x,y$ leaves $z$ isolated in $G-\{x,y\}$, so no Hamiltonian path joins $x$ and $y$. Both types of collections occur. In \ref{pan:four} the missing edges in each member form a nonempty matching, so the degree sum of each nonadjacent pair is $4$. In \ref{pan:five}, each of the two nonneighbours of $z$ has degree $3$, and if $xy$ is missing its endpoints both have degree $3$. Thus the required bound $5$ holds.

In \ref{pan:split}, the edge $xy$ belongs to every member, but $x,y$ have no common neighbour even in $G$. Hence $d_{\G}(x,y)=1$ and there is no rainbow $3$-path joining them. To check \eqref{eq:pan}, note that $d_i(x)=k$, $d_i(y)=n-k$ and $d_i(b)=n-2$ for each $b\in B$. Each pair $x,b$ has degree sum $n+k-2$. For $a\in A$, we have $d_i(a)=n-2$ if $n$ is even and $d_i(a)\ge n-3$ if $n$ is odd. Thus $d_i(a)+d_i(y)\ge n+k-2$ in either case. The only remaining nonedges are the edges of the deleted matching when $n$ is odd. Their endpoints have degree sum $2n-6\ge n+k-2$ since $n-k\ge4$.

In \ref{pan:seven}, every vertex has degree $4$, so $\sigma_2(G_i)=8=n+k-2$. Let $xy$ be one of the two edges of $2K_2$. A $4$-path from $x$ to $y$ in $G$ would have to use two adjacent internal vertices in the independent set of order three. This is impossible. Figure~\ref{fig:pan} illustrates the last two cases by showing the complements of the members.

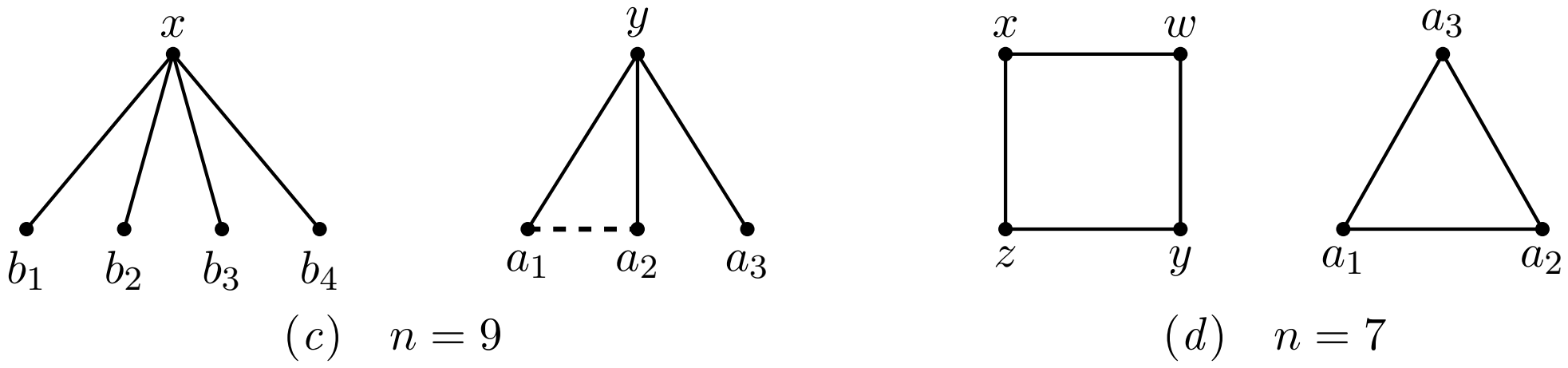
\begin{figure}[htbp]
\centering
\begin{tikzpicture}[x=1cm,y=1cm,every node/.style={font=\small}]
\begin{scope}
\coordinate (x) at (0,1.45);
\coordinate (y) at (3.85,1.45);
\foreach \i in {1,2,3,4}{
 \coordinate (b\i) at ({(\i-2.5)*.81},0);
 \draw[thick] (x)--(b\i);
 \fill (b\i) circle(1.7pt) node[below=1pt] {$b_{\i}$};}
\foreach \i in {1,2,3}{
 \coordinate (a\i) at ({3.85+(\i-2)*.91},0);
 \draw[thick] (y)--(a\i);
 \fill (a\i) circle(1.7pt) node[below=1pt] {$a_{\i}$};}
\draw[very thick,dashed] (a1)--(a2);
\fill (x) circle(1.7pt) node[above] {$x$};
\fill (y) circle(1.7pt) node[above] {$y$};
\node at (1.82,-.9) {(\textit{c})\quad $n=9$};
\end{scope}
\begin{scope}[shift={(6.9,0)}]
\draw[thick] (0,0)--(1.45,0)--(1.45,1.45)--(0,1.45)--cycle;
\draw[thick] (2.8,0)--(4.45,0)--(3.625,1.45)--cycle;
\foreach \a/\b/\c/\d in {0/0/z/below,1.45/0/y/below,1.45/1.45/w/above,0/1.45/x/above,2.8/0/a_1/below,4.45/0/a_2/below,3.625/1.45/a_3/above}
 {\fill (\a,\b) circle(1.7pt) node[\d] {$\c$};}
\node at (2.23,-.9) {(\textit{d})\quad $n=7$};
\end{scope}
\end{tikzpicture}
\caption{Complements in \ref{pan:split} and \ref{pan:seven}. The dashed edge is optional.}
\label{fig:pan}
\end{figure}

We now prove the converse. Fix distinct vertices $x,y\in V$ and put $U=V\setminus\{x,y\}$. For $i\in[n-1]$ let $X_i=N_i(x)\cap U$ and $Y_i=N_i(y)\cap U$.

\begin{claim}\label{cl:three}
If there is no rainbow $3$-path joining $x$ and $y$, then, after interchanging $x$ and $y$ if necessary, there is a partition $(A,B)$ of $U$ with $|A|=k-1$ and $|B|=n-k-1$ such that $xy\in E_i$, $X_i=A$ and $Y_i=B$ for every $i$.
\end{claim}
\begin{proof}
By \eqref{eq:delta}, both $|X_i|$ and $|Y_i|$ are at least $k-1$. We first show, without using the absence of a rainbow $3$-path, that
\begin{equation}\label{eq:sumXY}
 |X_i|+|Y_i|\ge n-2.
\end{equation}
This is immediate when $n=2k$. If it fails when $n=2k+1$, then $|X_i|=|Y_i|=k-1$. Thus $xy\in E_i$ and $d_i(x)=d_i(y)=k$. Since $|U|=2k-1$, some $z\in U$ belongs to neither set. Then $d_i(z)\le n-3$ and $d_i(x)+d_i(z)\le n+k-3$, contrary to \eqref{eq:pan}.

For $i\ne j$, we have $X_i\cap Y_j=\emptyset$, since a vertex in the intersection would give the desired path. Thus $|X_i|+|Y_j|\le n-2$ and $|X_j|+|Y_i|\le n-2$. Adding the two inequalities and applying \eqref{eq:sumXY} to $i$ and $j$ forces equality throughout. Hence $X_i=U\setminus Y_j$ for all $i\ne j$. Given two indices, we can choose a third one different from both, so all $X_i$ are the same set $A$, and all $Y_i$ are $B=U\setminus A$. If $xy\notin E_i$, then $d_i(x)+d_i(y)=n-2$, contrary to \eqref{eq:pan}. The sizes now follow from $|A|,|B|\ge k-1$ and $|A|+|B|=n-2$.
\end{proof}

For $n\ge6$, the partition in Claim~\ref{cl:three} forces all the assertions in \ref{pan:split}. Indeed, $d_i(x)=k$ and $xb\notin E_i$ for $b\in B$, so $d_i(b)\ge n-2$. Thus $b$ is adjacent to every vertex other than itself and $x$. For $a\in A$, the nonedge $ay$ gives $d_i(a)\ge n+k-2-(n-k)=2k-2$. Since $a$ misses $y$, it misses no vertex of $U\setminus\{a\}$ for even $n$ and at most one for odd $n$. This proves that the missing edges in $U$ form a matching in $A$ when $n$ is odd. For $n=4,5$, the same partition gives $d_G(x)=2$.

The next lemma treats short paths. Its proof uses a set of at least four colours. The number of colours available on an edge from the path to a vertex outside it will be important.

\begin{lemma}\label{lem:detour}
Let $P$ be a $t$-path in $K_V$ with $2\le t\le k$ and let $R\subseteq[n-1]$ with $|R|\ge4$. Suppose that no edge $uv$ of $P$ can be replaced by $uzwv$, where $z,w$ are distinct vertices outside $P$ and the three new edges receive distinct colours in $R$. Put
\[
Z=\{z\in V\setminus V(P): uz\in E_i\text{ for some }u\in V(P),\ i\in R\}.
\]
Then $|Z|\ge k$ and $Z$ is independent in $G_i$ for every $i\in R$. In particular, $n\in\{5,7\}$ and $|Z|=k$.
\end{lemma}
\begin{proof}
Put $W=V\setminus V(P)$ and let $A_i(u)=N_i(u)\cap W$ for $u\in V(P)$ and $i\in R$. Consider consecutive vertices $u,v$ of $P$ in either order. We first prove that
\begin{equation}\label{eq:propagate}
 z\in A_i(u)\ \Longrightarrow\
 \bigl|\{j\in R\setminus\{i\}:z\notin A_j(v)\}\bigr|\le1.
\end{equation}
Otherwise there are distinct $j,h\in R\setminus\{i\}$ such that $z$ belongs to neither $A_j(v)$ nor $A_h(v)$. Interchange $j,h$ if necessary so that $|A_j(v)|\ge |A_h(v)|$. Every $w\in A_j(v)$ is different from $z$. If $zw\in E_h$, then $uzwv$ has colours $i,h,j$, a contradiction. Thus $z$ misses $v$ and all of $A_j(v)$ in $G_h$. This contradicts \eqref{eq:pan}, since
\[
 \begin{aligned}
 d_h(z)+d_h(v)&\le (n-2-|A_j(v)|)+(t-1+|A_h(v)|)\\
 &\le n+t-3\le n+k-3.
 \end{aligned}
\]

For $z\in Z$, some vertex of $P$ is joined to $z$ in a colour of $R$. By \eqref{eq:propagate}, each of its neighbours along $P$ is joined to $z$ in at least $|R|-2\ge2$ colours of $R$. Repeating this argument along the path reaches every other vertex. Applying it once more from a neighbour of the initial vertex back to that vertex shows that
\begin{equation}\label{eq:support}
 |\C(uz)\cap R|\ge2\quad\text{for each }u\in V(P),\ z\in Z.
\end{equation}

Suppose that $zw\in E_h$ for distinct $z,w\in Z$ and some $h\in R$. Fix an edge $uv$ of $P$. Each of $uz$ and $vw$ admits a colour in $R\setminus\{h\}$ by \eqref{eq:support}. If these colours can be chosen to be different, we obtain the forbidden path $uzwv$. Otherwise the two sets of available colours after removing $h$ are the same singleton, say $\{i\}$. Thus
\[
 \C(uz)\cap R=\C(vw)\cap R=\{h,i\}.
\]
Applying the same argument to $uwzv$ shows that $\C(vz)\cap R$ also has size two and contains $h$. Now $uz\in E_h$, whereas $vz$ misses $|R|-2\ge2$ colours of $R\setminus\{h\}$. This contradicts \eqref{eq:propagate} with $i$ there replaced by $h$. Hence $Z$ is independent in each $G_i$ with $i\in R$.

If $Z=W$, then $|Z|=n-t\ge n-k\ge k$. Otherwise take $z\in W\setminus Z$. In each $G_i$ with $i\in R$ the vertex $z$ has no neighbour on $P$, and every vertex $v$ of $P$ has all its neighbours outside $P$ in $Z$. Applying \eqref{eq:pan} to $zv$ gives
\[
 n+k-2\le d_i(z)+d_i(v)\le(n-t-1)+(t-1+|Z|)=n-2+|Z|.
\]
This again gives $|Z|\ge k$. Since $k\ge2$, we can apply \eqref{eq:pan} to two vertices of $Z$. Their degrees are at most $n-|Z|$, so
\[
 n+k-2\le2(n-|Z|)\le2(n-k).
\]
Thus $3k\le n+2$. For even $n$ this implies $k\le2$, but $n=4$ has only three colours. For odd $n$ we get $k\le3$. Substitution of $n=5,7$ into the same inequalities gives $|Z|=k$ in both cases.
\end{proof}

Apply Lemma~\ref{lem:detour} to the single pair $xy$ in $K_V$ with $R=[n-1]$ when $n\ge5$. The pair itself need not belong to a member. If there is no rainbow $4$-path joining $x$ and $y$, the lemma gives $n=5$ or $7$. When $n=5$, the unique vertex of $U\setminus Z$ misses both $x$ and $y$ in every member and hence has degree at most two in $G$. When $n=7$, the independent set $Z$ has three vertices. Each has degree at most four in each member. Since every two of them have degree sum at least eight, all three are adjacent to every vertex outside $Z$ in every member. Write $U\setminus Z=\{z,w\}$. No edge joins $\{x,y\}$ to $\{z,w\}$ in $G$. Each of these four vertices has degree at most four in each member, so \eqref{eq:pan} applied to $xz$ forces $xy,zw\in E_i$ for every $i$. This gives exactly \ref{pan:seven}.

\begin{claim}\label{cl:longpan}
If $n\ge6$, then there is a rainbow $\ell$-path joining $x$ and $y$ for each $\ell\in[5,n]$. If $n\ge6$ and $\ell\ge n-k+2$, the set of colours can be prescribed.
\end{claim}
\begin{proof}
First suppose that $n-k+2\le\ell\le n$. In this range we can even prescribe a set $J$ of $\ell-1$ colours. Fix $j\in J$. The degree sum of each nonadjacent pair in $G_j[U]$ is at least $n+k-6\ge n-3=|U|-1$, since $k\ge3$. Apply Corollary~\ref{cor:path} to $|U|-1$ copies of $G_j[U]$ to obtain a Hamiltonian path in $G_j[U]$. Take $\ell-2$ consecutive vertices on this path and let $W$ consist of them together with $x,y$. For each $i\in J$,
\[
 \sigma_2(G_i[W])\ge n+k-2-2(n-\ell)
 =\ell+(\ell-n+k-2)\ge\ell.
\]
The union of the $\ell-1$ graphs $G_i[W]$, $i\in J$, contains the chosen path on $W\setminus\{x,y\}$. Hence Theorem~\ref{thm:connected} gives a rainbow Hamiltonian path on $W$ from $x$ to $y$. It uses exactly the colours of $J$.

It remains to consider $5\le\ell\le n-k+1$. If there is no rainbow $3$-path from $x$ to $y$, use the partition from Claim~\ref{cl:three}, reversing the desired path if the endpoints were interchanged. Take $a\in A$ and distinct $b_1,\dots,b_{\ell-3}\in B$. There are enough vertices since $\ell-3\le n-k-2<|B|$. Every edge of
\[
 xab_1\cdots b_{\ell-3}y
\]
is common by \ref{pan:split}, so the path can be coloured with distinct colours.

Now suppose a rainbow $3$-path exists. Proceed by induction on $\ell$ in the remaining range and put $t=\ell-2$. Then $3\le t\le n-k-1\le k$. For $t=3$ we have the desired starting path. If $t=4$, then $n-k+1\ge6$ implies $n\ge9$, so the preceding application of Lemma~\ref{lem:detour} gives a rainbow $4$-path. For $t\ge5$ the induction hypothesis applies. Let $P$ be the resulting rainbow $t$-path from $x$ to $y$ and let $R$ be the set of its $n-t\ge k+1\ge4$ unused colours. If an edge can be replaced as in Lemma~\ref{lem:detour}, the resulting rainbow path has order $t+2=\ell$. Otherwise the lemma gives $n=7$, $t=3$ and $|Z|=3$. As proved above, each member indexed by $R$ contains all the edges between $Z$ and $V\setminus Z$. Write $P=xuy$ and choose distinct $z,w\in Z$. The four edges of $xzuwy$ can be assigned the four colours of $R$ in an arbitrary order. This proves the claim.
\end{proof}

By Claim~\ref{cl:three}, Lemma~\ref{lem:detour} and Claim~\ref{cl:longpan}, when $n\ge6$ the absence of a rainbow path of some order in $[3,n]$ forces \ref{pan:split} or \ref{pan:seven}. We finish the two smaller orders separately.

For $n=4,5$ the bound in \eqref{eq:pan} is $n$. If $\delta(G)\ge3$, then $G[U]$ has a Hamiltonian path. Indeed, for $n=4$ the graph $G$ is complete. For $n=5$ each vertex of the three-vertex graph $G[U]$ has degree at least one, so this graph has at least two edges. Theorem~\ref{thm:connected} therefore gives a rainbow Hamiltonian path from $x$ to $y$ in both cases.

For $n=4$, $\delta(G)<3$ means that some pair is missing in every member. Since the missing edges of each member form a matching, this is precisely \ref{pan:four}. For $n=5$, if $\delta(G)<3$, then by \eqref{eq:delta} some vertex $z$ has the same two neighbours $x,y$ in every member. Each of its two nonneighbours has degree at least $5-2=3$ in each member and hence is adjacent to every vertex other than itself and $z$. This gives \ref{pan:five}. Now suppose that $\delta(G)\ge 3$. By Claim~\ref{cl:three}, there exists a rainbow $3$-path joining $x$ and $y$. If $n=5$ and there is no rainbow $4$-path joining $x$ and $y$, then the application of Lemma~\ref{lem:detour} to the pair $xy$ above gives a vertex of degree at most two in $G$, a contradiction.

Thus outside the four listed cases every pair $x,y$ has a rainbow path of every order from $3$ to $n$. If $xy\in E(G)$, then $d_{\G}(x,y)=1$ and $xy$ itself gives the order $2$. Otherwise $d_{\G}(x,y)=2$. This proves rainbow panconnectivity. The same paths show that $G$ is panconnected, and the four obstructions at the beginning of this section already prevent panconnectivity of $G$. This proves Theorem~\ref{thm:pan} and the asserted equivalence for the union graph.
\end{proof}

\medskip
Each exceptional collection in Theorem~\ref{thm:pan} has $\sigma_2(G_i)=n+k-2$ for every $i$. For \ref{pan:four}, this follows because each endpoint of a common nonedge has degree at most two. The calculations for the other three cases were given above. Increasing the bound by one therefore guarantees rainbow panconnectivity. We conclude by showing that we may also prescribe the set of colours.

\begin{corollary}\label{cor:prescribe}
Let $n\ge4$ and let $\G=\{G_1,\dots,G_{n-1}\}$ be a collection of graphs of order $n$ on the same vertex set $V$. If $\sigma_2(G_i)\ge n+\lfloor n/2\rfloor-1$ for every $i$, then for every pair of distinct vertices $x,y$, each $\ell\in[3,n]$ and each $J\subseteq[n-1]$ of size $\ell-1$, there is a rainbow $\ell$-path from $x$ to $y$ with colour set $J$. If $\ell\ge\lceil n/2\rceil+2$, its vertex set may also be prescribed as an arbitrary $\ell$-element set containing $x,y$.
\end{corollary}
\begin{proof}
As before let $k=\lfloor n/2\rfloor$. The argument for \eqref{eq:delta} gives $\delta(G_i)\ge k+1$. For $\ell=3$ and $J=\{i,j\}$, we have $|N_i(x)\cap N_j(y)|\ge2(k+1)-n\ge1$. A vertex of the intersection gives the required path.

If $\ell\ge n-k+2$, let $W$ be the prescribed vertex set. Each nonadjacent pair in $G_i[W]$ has degree sum at least $n+k-1-2(n-\ell)=\ell+1+(\ell-n+k-2)\ge\ell+1$. Apply Corollary~\ref{cor:connected} to the $\ell-1$ graphs $G_i[W]$ with $i\in J$. The resulting Hamiltonian path from $x$ to $y$ on $W$ uses exactly the colours of $J$.

For $4\le\ell\le n-k+1$, we proceed by induction on $\ell$. Assume that the assertion holds for each integer $s$ with $3\le s<\ell$ and each set of $s-1$ colours. Put $t=\ell-2\le k$, choose distinct $p,q\in J$ and put $J'=J\setminus\{p,q\}$. For $t\ge3$, take a rainbow $t$-path $P$ from $x$ to $y$ with colour set $J'$ by the case $t=3$ or by induction. Denote the colour of each edge $uv$ by $c(uv)$. For the initial case $\ell=4$, we have $t=2$. In this case, let $P$ consist of the pair $xy$ in $K_V$ and label it with the unique element of $J'$, even if the pair is absent in that colour.

It suffices to replace some $uv$ by $uzwv$ using two distinct vertices outside $P$ and the three colours $p,q,c(uv)$ in some order. Indeed, the retained edges have colours $J'\setminus\{c(uv)\}$. Suppose no such replacement exists. Put $W=V\setminus V(P)$ and $A_i(u)=N_i(u)\cap W$. Fix $uv$ and consider the six sets $A_i(u),A_i(v)$ for $i\in\{p,q,c(uv)\}$. Choose one of maximum size, say $A_i(u)$ after interchanging $u,v$ if necessary. Denote the other two colours by $j,h$, where $|A_j(v)|\ge|A_h(v)|$.

If $z\in A_i(u)\setminus A_h(v)$, then in $G_h$ the vertex $z$ misses $v$ and every vertex of $A_j(v)\setminus\{z\}$. Otherwise we could use colours $i,h,j$ on a replacement. Hence
\[
 d_h(z)+d_h(v)\le (n-1-|A_j(v)|)+(t-1+|A_h(v)|)
 \le n+t-2\le n+k-2,
\]
a contradiction. Therefore $A_i(u)\subseteq A_h(v)$, and maximality gives equality. Since $|A_h(v)|\le |A_j(v)|\le |A_i(u)|$, we may interchange $j,h$ to get $A_j(v)=A_i(u)$ as well.

Thus every set of maximum size equals both sets of the other two colours at the opposite endpoint. Apply this to $A_h(v)$ and $A_j(v)$ to obtain equality with $A_j(u)$ and $A_h(u)$, and then to $A_j(u)$ to include $A_i(v)$. All six sets coincide. As $p$ occurs in the triple for each edge, following $P$ shows that the common set, say $A$, is the same for all edges. It has size at least $k+1-(t-1)\ge2$. It is independent in $G_p$, since otherwise an edge $zw$ in $G_p[A]$ would allow the replacement $uzwv$ in colours $q,p,c(uv)$.

A vertex of $A$ has degree at most $n-|A|$ in $G_p$, so $|A|\le n-k-1\le k$. Since $|W|=n-t\ge n-k>n-k-1\ge |A|$, we can choose $z\in W\setminus A$. Then $z$ has no neighbour on $P$ in $G_p$. For each $v\in V(P)$ the nonedge $zv$ gives the contradiction
\[
 n+k-1\le d_p(z)+d_p(v)\le (n-t-1)+(t-1+|A|)\le n+k-2.\qedhere
\]
\end{proof}

For $n\ge5$, the order bound in Corollary~\ref{cor:prescribe} cannot be decreased. Put $s=n-k+1=\lceil n/2\rceil+1$. Let $W$ consist of $x,y$ and two disjoint nonempty cliques of total order $s-2$, with no edges between the cliques. Join $x$ and $y$ to each other and to both cliques. Add $n-s$ vertices adjacent to all other vertices, including each other. The only nonadjacent pairs in the resulting graph $H$ have one vertex in each clique. Their degree sum in $H[W]$ is $s$, so $\sigma_2(H)=s+2(n-s)=n+k-1$. In $n-1$ copies of $H$, a rainbow $s$-path on $W$ from $x$ to $y$ would leave a spanning path in the two disjoint cliques upon deletion of $x,y$, which is impossible.

\section*{Funding}
This work is supported by the National Natural Science Foundation of China (Grant Nos. 12371347, 12271337).

\section*{Declaration of generative AI use}
%\noindent\textbf{Conflict of interest} The authors declare that they have no known competing financial interests or personal relationships that could have appeared to influence the work reported in this paper.\\
%\textbf{Data availability} No datasets were generated or analysed during the current study.

%\noindent\textbf{Declaration of generative AI use}
During the preparation of this manuscript, the authors used ChatGPT (OpenAI) to assist with the development and refinement of proofs, language editing and the presentation of mathematical arguments. The authors take full responsibility for the accuracy and integrity of the manuscript.

\end{spacing}

\begin{thebibliography}{99}

\bibitem{Bradshaw} P. Bradshaw, Transversals and bipancyclicity in bipartite graph families, \emph{Electron. J. Combin.}, \textbf{28}(4)(2021), \#P4.25.

\bibitem{Cheng} Y.Y. Cheng, W.T. Sun, G.H. Wang, L. Wei, Transversal Hamilton paths and cycles, \emph{SIAM J. Discrete Math.}, \textbf{40}(3)(2026), 1168--1205.

\bibitem{CWZ} Y.Y. Cheng, G.H. Wang, Y. Zhao, Rainbow pancyclicity in graph systems, \emph{Electron. J. Combin.}, \textbf{28}(3)(2021), \#P3.24.

\bibitem{Dirac} G.A. Dirac, Some theorems on abstract graphs, \emph{Proc. London Math. Soc.} (3), \textbf{2}(1952), 69--81.

\bibitem{Joos} F. Joos, J. Kim, On a rainbow version of Dirac's theorem, \emph{Bull. Lond. Math. Soc.}, \textbf{52}(3)(2020), 498--504.

\bibitem{Li2023} L.Y. Li, P. Li, X.L. Li, Rainbow structures in a collection of graphs with degree conditions, \emph{J. Graph Theory}, \textbf{104}(2)(2023), 341--359.

\bibitem{LiLuo} Y.P. Li, R. Luo, Ore's theorem for rainbow Hamiltonian-connected graphs, 2025, \href{https://arxiv.org/abs/2512.12143}{\mbox{arXiv:2512.12143}}.

\bibitem{LWY} L.Y. Li, Y.B. Wang, G.Y. Yan, Pancyclicity in graph families with the Ore-type condition, arXiv:2604.27535.

\bibitem{Ma} M.H. Ma, L.H. You, X.X. Zhang, Rainbow panconnectivity in a graph collection, submitted, \href{https://arxiv.org/abs/2605.25907}{\mbox{arXiv:2605.25907}}.

\bibitem{Ore60} O. Ore, Note on Hamilton circuits, \emph{Amer. Math. Monthly}, \textbf{67}(1)(1960), 55.

\bibitem{Ore} O. Ore, Hamilton connected graphs, \emph{J. Math. Pures Appl.} (9), \textbf{42}(1963), 21--27.

\bibitem{Sun} W.T. Sun, G.H. Wang, L. Wei, Transversal panconnectedness in graph collections, \emph{Electron. J. Combin.}, \textbf{32}(4)(2025), \#P4.17.

\bibitem{SunandWang} W.T. Sun, G.H. Wang, L. Wei, Transversal Structures in Graph Systems: A Survey, in: Sum(m)it280, Bolyai Society Mathematical Studies, vol. 32, Springer, 2026, 355--384.

\bibitem{Williamson} J.E. Williamson, Panconnected graphs II, \emph{Period. Math. Hungar.}, \textbf{8}(2)(1977), \mbox{105--116}.

\bibitem{ZYpath} X.X. Zhang, L.H. You, Rainbow Hamiltonian paths in graph collections under edge-size conditions, arXiv:2610.41203.

\bibitem{ZYpan} X.X. Zhang, L.H. You, Rainbow panconnectivity in graph collections under edge-size and spectral conditions, arXiv:2612.19594.

\end{thebibliography}
\end{document}